\documentclass[11pt]{article}

\usepackage[margin=1.1in]{geometry}
\usepackage{amsmath,amssymb,amsthm,mathtools}
\usepackage{mathpazo}
\usepackage{mathrsfs}
\usepackage{bm}
\usepackage{tikz-cd}
\usepackage{booktabs}
\usepackage{enumitem}
\usepackage{microtype}
\usepackage[colorlinks=true,linkcolor=blue!55!black,citecolor=blue!55!black,urlcolor=blue!55!black]{hyperref}

\theoremstyle{plain}
\newtheorem{theorem}{Theorem}[section]
\newtheorem{proposition}[theorem]{Proposition}
\newtheorem{lemma}[theorem]{Lemma}
\newtheorem{corollary}[theorem]{Corollary}

\theoremstyle{definition}
\newtheorem{definition}[theorem]{Definition}
\newtheorem{example}[theorem]{Example}

\theoremstyle{remark}

\newcommand{\C}{\mathbb{C}}
\newcommand{\R}{\mathbb{R}}
\newcommand{\Z}{\mathbb{Z}}
\newcommand{\Q}{\mathbb{Q}}
\newcommand{\N}{\mathbb{N}}
\newcommand{\F}{\mathbb{F}}
\newcommand{\PP}{\mathbb{P}}
\newcommand{\Aff}{\mathbb{A}}

\DeclareMathOperator{\GL}{GL}
\newcommand{\gl}{\mathfrak{gl}}
\DeclareMathOperator{\End}{End}
\DeclareMathOperator{\Hom}{Hom}
\DeclareMathOperator{\RHom}{RHom}
\DeclareMathOperator{\Rep}{Rep}
\DeclareMathOperator{\Coh}{Coh}
\DeclareMathOperator{\Perf}{Perf}
\DeclareMathOperator{\MF}{MF}
\DeclareMathOperator{\Pic}{Pic}
\DeclareMathOperator{\Spec}{Spec}
\DeclareMathOperator{\Stab}{Stab}
\DeclareMathOperator{\Conf}{Conf}
\DeclareMathOperator{\Irr}{Irr}
\DeclareMathOperator{\Aut}{Aut}
\DeclareMathOperator{\Mat}{Mat}
\DeclareMathOperator{\Ad}{Ad}
\DeclareMathOperator{\Tr}{Tr}
\DeclareMathOperator{\rk}{rk}
\DeclareMathOperator{\im}{im}
\DeclareMathOperator{\coker}{coker}
\DeclareMathOperator{\supp}{supp}

\DeclareMathOperator{\thick}{thick}
\newcommand{\Id}{\mathrm{Id}}
\DeclareMathOperator{\Frac}{Frac}
\DeclareMathOperator{\Tot}{Tot}
\DeclareMathOperator{\Sym}{Sym}
\DeclareMathOperator{\Cone}{Cone}
\DeclareMathOperator{\Fun}{Fun}
\DeclareMathOperator{\Face}{Face}
\newcommand{\pt}{\mathrm{pt}}

\newcommand{\ov}[1]{\overline{#1}}
\newcommand{\wt}[1]{\widetilde{#1}}
\newcommand{\wh}[1]{\widehat{#1}}

\title{\textbf{The K\"unneth formula for preprojective stacks and\\
integral slope factorization for the twisted Hall product}}
\author{Yehao Zhou\thanks{Center for Mathematics and Interdisciplinary Sciences,
Fudan University, Shanghai 200433, China.\newline
Shanghai Institute for Mathematics and Interdisciplinary Sciences (SIMIS),
Shanghai 200433, China.\newline
Email: \href{mailto:yehao.zhou@simis.cn}{\nolinkurl{yehao.zhou@simis.cn}}}, Tianqing Zhu\thanks{Department of Mathematics, Columbia University, New York City, New York.\newline Email: \href{mailto:tz2611@columbia.edu}{\nolinkurl{tz2611@columbia.edu}}}}
\date{November 23, 2026}

\begin{document}
\maketitle

\begin{abstract}
For a finite quiver $Q=(I,E)$ with full coefficient torus $T$, we prove an integral K\"unneth isomorphism
\[
K_T(\mathcal{Y}_{v_1}^{\overline{Q}}) \otimes_{R(T)} K_T(\mathcal{Y}_{v_2}^{\overline{Q}}) \xrightarrow{\;\sim\;} K_T(\mathcal{Y}_{v_1}^{\overline{Q}} \times \mathcal{Y}_{v_2}^{\overline{Q}})
\]
for derived preprojective stacks with the diagonal $T$-action. Via dimensional reduction, this reduces to a universal spectrum-level K\"unneth equivalence for the classical incidence stack $\mathcal{Z}_v^{Q^l}$, which we establish by refined Jordan stratification and equivariant localization. For every continuous curve $\mu:\mathbb{R}\to\mathbb{R}^I$ whose coordinates increase strictly from $-\infty$ to $+\infty$, we construct a semiorthogonal decomposition of $D^b\mathrm{Coh}_T(\mathcal{Y}_v^{\overline{Q}})$ by twisted Hall images of external slope windows. Combining this with the K\"unneth isomorphism yields an integral ordered factorization
\[
\overrightarrow{\bigotimes}_{t\in\mathbb{R}} \mathcal{B}_{\mu(t)}^{\mathrm{win}} \xrightarrow{\;\sim\;} \mathcal{A}_Q^{+,\mathrm{twist}}
\]
of the twisted preprojective $K$-theoretic Hall algebra over $R(T)$. Over $\operatorname{Frac} R(T)$, the window subalgebras identify with Negu\c{t}'s shuffle slope spaces, and the twisted Hall product $*_{\mathrm{int}}$ matches the shuffle product $*$ up to an explicit non-symmetric unit bicharacter $C(u,v)\in R(T)^\times$.
\end{abstract}

\section{Introduction}

Representation stacks of preprojective algebras carry Hall algebras tied to the quantum groups
acting on Nakajima quiver varieties~\cite{Nak01}. Their cohomological, categorical, and
$K$-theoretic forms have been studied in
\cite{KS11,Dav17,YZ18,SV20,Dav23,Pad19,Pad23,VV22,VV23,Zhu25}. This paper develops external
products and slope factorizations for preprojective stacks integrally over the representation
ring $R(T)$ of the coefficient torus, rather than after passing to $\Frac R(T)$.

Two obstacles separate categorical decompositions from an integral algebra factorization. First,
a semiorthogonal decomposition of the coherent derived category of a preprojective stack
produces \emph{external} windows on products of stacks. Turning these into a tensor product of
single-block factors over $R(T)$ requires an integral K\"unneth isomorphism. Second, the slope
windows are not closed under the ordinary Hall product $*$, even for one vertex with no arrows
(Example~\ref{ex:one-vertex-no-arrows}). Twisting Hall induction by a twisted determinant line
bundle restores closure and yields the twisted Hall algebra $\mathcal{A}_Q^{+,\mathrm{twist}}$,
whose multiplication $*_{\mathrm{int}}$ matches the shuffle product up to an explicit unit
bicharacter.

Let $Q = (I,E)$ be a finite quiver, allowing loops and multiple arrows, and set $\N = \Z_{\ge 0}$.
For a dimension vector $\mathbf{v} \in \N^I$, fix vector spaces $V_i$ of dimension $v_i$ and
put $G_{\mathbf{v}} = \prod_{i\in I} \GL(V_i)$ and $\mathfrak{g}_{\mathbf{v}} = \bigoplus_{i\in I}\End(V_i)$.
The moment map $\mu_{\mathbf{v}}$ on $T^*\Rep_Q(\mathbf{v}) = \Rep_{\ov{Q}}(\mathbf{v})$ defines
the derived preprojective stack (the derived moment fibre)
\[
  \mathcal{Y}_{\mathbf{v}}^{\ov{Q}} = [\mu_{\mathbf{v}}^{-1}(0)/G_{\mathbf{v}}].
\]
Throughout, the full coefficient torus $T = \C_q^* \times \prod_{e\in E} \C_{t_e}^*$ acts on
doubled representations $(X_e, Y_{e^*})$ by $(t_e^{-1} X_e,\, t_e q^{-1} Y_{e^*})$, with
representation ring $R(T) = \Z[q^{\pm 1}, t_e^{\pm 1} \mid e\in E]$. Write
$K_T(\mathcal{X}) = K_0(D^b\Coh_T(\mathcal{X}))$. The ordinary Hall algebra
$\mathcal{A}_Q^+ = (\bigoplus_{\mathbf{v}} K_T(\mathcal{Y}_{\mathbf{v}}^{\ov{Q}}), *)$ and its
twisted version $\mathcal{A}_Q^{+,\mathrm{twist}}$ share the same underlying $R(T)$-module. On a
two-step flag with subrepresentation $V'$ of dimension $\mathbf{v}_1$ and quotient $V''$ of
dimension $\mathbf{v}_2$, the twisted multiplication $*_{\mathrm{int}}$ twists categorical Hall
induction by the twisted determinant line
\[
  \mathcal{L}_{\mathbf{v}_1,\mathbf{v}_2}^{\mathrm{int}}
  = \det(U) \otimes \det(B)^{-1}[r-s],
\]
where $U = \bigoplus_i \Hom(V''_i, V'_i)$,
$B = \bigoplus_{e:i\to j} t_e^{-1}\Hom(V''_i, V'_j)$, $r = \rk\, U$, and $s = \rk\, B$
(see~\eqref{eq:twisted-det}).

\subsection{The preprojective K\"unneth formula}

Our first main theorem establishes the integral K\"unneth property for derived preprojective
stacks.

\begin{theorem}[Theorem~\ref{thm:preproj-kunneth}]\label{thm:intro-preproj-kunneth}
For $\mathbf{v}_1, \mathbf{v}_2 \in \N^I$, external product induces an isomorphism of
$R(T)$-modules
\[
  \kappa_{\mathbf{v}_1,\mathbf{v}_2}\colon
  K_T(\mathcal{Y}_{\mathbf{v}_1}^{\ov{Q}}) \otimes_{R(T)} K_T(\mathcal{Y}_{\mathbf{v}_2}^{\ov{Q}})
  \xrightarrow{\;\sim\;}
  K_T(\mathcal{Y}_{\mathbf{v}_1}^{\ov{Q}} \times \mathcal{Y}_{\mathbf{v}_2}^{\ov{Q}}),
\]
with the diagonal $T$-action on the target.
\end{theorem}

Varagnolo--Vasserot compare rationalized coherent Grothendieck groups using two cuts of the
tripled cubic potential~\cite[\S1.3 and Lemma~2.4.1(a)]{VV22}. Liu proves the preprojective
external-product formula after localization and handles the nilpotent endomorphism locus
integrally, noting that odd Borel--Moore homology of eigenvalue configuration spaces obstructs
extending his homological proof to arbitrary endomorphisms~\cite[\S3.3 and Appendix~A]{Liu25}.
P\u{a}durariu's K\"unneth question~\cite[\S3.6]{Pad23-2} uses separate coefficient torus actions
on the two factors and remains distinct: Theorem~\ref{thm:intro-preproj-kunneth} uses the
diagonal $T$-action, which is required both to match the two cuts under a single auxiliary
grading and to factor the $R(T)$-algebra $\mathcal{A}_Q^{+,\mathrm{twist}}$.

Let $\mathcal{Z}_{\mathbf{v}}^{Q^l}$ be the classical incidence stack parametrizing
$Q$-representations $(X_e)_{e\in E}$ equipped with an endomorphism $(\omega_i)_{i\in I}$
(so $\omega_{t(e)} X_e = X_e \omega_{s(e)}$ for every $e\in E$), where $T$ scales $X_e$ by
$t_e^{-1}$ and $\omega_i$ by $q$. Write $\mathbf{K}_T$ for the connective coherent $K$-theory
spectrum and $A_T = K(\Rep(T))$. Theorem~\ref{thm:intro-preproj-kunneth} follows from a
stronger spectrum-level result for $\mathcal{Z}_{\mathbf{v}}^{Q^l}$.

\begin{theorem}[Theorem~\ref{thm:incidence-kunneth}]\label{thm:intro-incidence-kunneth}
For every finite-type quotient stack $\mathcal{W} = [W/G']$ whose complex scheme $W$ carries
commuting actions of $T$ and a complex linear algebraic group $G'$, external product induces an
equivalence of $A_T$-modules
\[
  \mathbf{K}_T(\mathcal{Z}_{\mathbf{v}}^{Q^l}) \otimes_{A_T}^{\mathbb{L}} \mathbf{K}_T(\mathcal{W})
  \xrightarrow{\;\sim\;}
  \mathbf{K}_T(\mathcal{Z}_{\mathbf{v}}^{Q^l} \times \mathcal{W}),
\]
with the diagonal $T$-action on the product.
\end{theorem}

The proof stratifies $\mathfrak{g}_{\mathbf{v}}$ by refined Jordan data recording the Jordan
types of all $\omega_i$ together with eigenvalue coincidences across vertices. Over each
stratum the incidence projection is a vector bundle, and the base stratum identifies with a
quotient of an eigenvalue configuration space $\Conf_K(\C)$ by an algebraic group whose
reductive quotient retains the permutations of identical Jordan columns. After eliminating the
unipotent radical by Quillen d\'evissage, equivariant localization along eigenvalue collisions
inducts on $K$ within the class of possibly disconnected reductive stabilizers. Gluing along the
dimension filtration proves Theorem~\ref{thm:intro-incidence-kunneth}.

Dimensional reduction along two cuts of the canonical cubic potential then compares
$\mathcal{Z}_{\mathbf{v}}^{Q^l}$ with $\mathcal{Y}_{\mathbf{v}}^{\ov{Q}}$ via a regrading
automorphism that uses only the $\C_q^*$-factor (the arrow factors $\C_{t_e}^*$ act trivially on
$\mathfrak{g}_{\mathbf{v}}$ and are carried along unchanged). Because this regrading passes
through the 2-periodic category $\MF_T^{\mathrm{gr}}$ of graded matrix factorizations, where the
grading shift acts by $[-2a]$, the comparison takes place on $K_0$, where connectivity yields
$\pi_0(M \otimes_{A_T}^{\mathbb{L}} N) = \pi_0 M \otimes_{R(T)} \pi_0 N$.

The second cut is indispensable: external products do not satisfy K\"unneth for arbitrary
symmetric quivers with potential, even with a regular linear cut.

\begin{example}\label{ex:counterexample}
Consider one vertex with three loops $x,y,p$ and potential $W' = p(y^2 - x^3 + x)$, equipped
with auxiliary grading weights $(0,0,2)$ and trivial coefficient torus. Let
$U = \{y^2 = x^3 - x\} \subset \Aff^2$, and let $E$ be its smooth projective completion with
$E \setminus U = \{O\}$. In dimension one the gauge group $\GL_1$ acts trivially. Graded
dimensional reduction~\eqref{eq:koszul-eq} for the $p$-cut identifies the category
$\MF^{\mathrm{gr}}([\Aff^3/\GL_1], W')$ of graded matrix factorizations with
$D^b\Coh(U \times B\GL_1)$, giving
\[
  K_0\bigl(\MF^{\mathrm{gr}}([\Aff^3/\GL_1], W')\bigr) \cong K_0(U) \otimes_{\Z} \Z[z^{\pm 1}].
\]
On a product with one common auxiliary grading and the sum of the two potentials, the Koszul
kernel is the external product of the factor kernels (Section~\ref{sec:dim-red}). Thus the
critical external product for dimension pair $(1,1)$ is
\begin{equation}\label{eq:counterex-map}
  K_0(U) \otimes_{\Z} K_0(U) \longrightarrow K_0(U \times U)
\end{equation}
tensored with $\Z[z_1^{\pm 1}, z_2^{\pm 1}]$.

Write $\Delta_U \subset U \times U$ for the diagonal and $\pi_1, \pi_2$ for the projections.
Since $U$ and $U \times U$ are smooth, $\det\colon K_0 \to \Pic$ is a group homomorphism, and
for virtual bundles $\alpha,\beta$ on $U$,
\[
  \det(\alpha \boxtimes \beta) = \pi_1^*\det(\alpha)^{\rk\,\beta} \otimes \pi_2^*\det(\beta)^{\rk\,\alpha}.
\]
The determinant of any external-product sum therefore restricts to the same class in $\Pic(U)$
on every fibre $\{a\} \times U$. By contrast, $\mathcal{O}(\Delta_U)|_{\{a\}\times U} = \mathcal{O}_U(a)$.
Choose $a,b \in U$ such that $a - b$ has infinite order in $E(\C)$. Because
$\Pic(U) = \Pic(E)/\langle \mathcal{O}_E(O) \rangle$, comparing degrees on $E$ gives
\[
  \mathcal{O}_U(m(a-b)) \cong \mathcal{O}_U
  \implies \mathcal{O}_E(m(a-b)) \cong \mathcal{O}_E
  \implies m(a-b) = 0 \text{ in } E(\C).
\]
No positive multiple of $[\mathcal{O}(\Delta_U)]$ lies in the image of~\eqref{eq:counterex-map}.
Applying the augmentation $z_1, z_2 \mapsto 1$ yields the same obstruction gauge-equivariantly
(for $\GL_1 \times \GL_1$), and it persists after tensoring with $\Q$.
\end{example}

\subsection{Integral slope factorization}

Let $\mu\colon \R \to \R^I$ be a continuous curve whose coordinates $\mu_i$ are strictly
increasing and satisfy $\lim_{t\to \pm\infty} \mu_i(t) = \pm\infty$ (a \emph{catty-corner
curve}). Negu\c{t} proves the shuffle algebra factorization over $\Frac R(T)$ for affine lines
\cite[Theorem~1.1]{Neg23} and for catty-corner curves~\cite[Proposition~3.3]{Neg26}. On the
categorical side, the straight-line decompositions of~\cite{PT25} and the quadratic-form
constructions of~\cite[Theorems~2.1.6 and~3.5.6]{BP26} treat affine models. Here we construct
the categorical decomposition for an arbitrary continuous catty-corner curve by minimizing a
strictly convex potential built from the inverse functions $\mu_i^{-1}$.

Let $A_Q = (A_{ij})$ be the adjacency matrix of $Q$, and define the orientation shift
$\boldsymbol{\delta}(\mathbf{v}) \in \R^I$ by
$\boldsymbol{\delta}(\mathbf{v})_i = \frac{1}{2}\sum_j (A_{ij} - A_{ji}) v_j$
(see~\eqref{eq:orientation-shift}). Under dimensional reduction, the quasi-BPS window of centre
$\mathbf{m} + \boldsymbol{\delta}(\mathbf{v})$ defines a full subcategory
$\mathcal{S}_{\mathbf{m},\mathbf{v}} \subset D^b\Coh_T(\mathcal{Y}_{\mathbf{v}}^{\ov{Q}})$.
On a product of blocks we take the sum of the block potentials, the diagonal $T$-action, and one
common auxiliary grading, obtaining the external window
$\mathcal{S}_{\mu(t_\bullet),\mathbf{v}_\bullet}^{\mathrm{ext}}$.

\begin{theorem}[Theorem~\ref{thm:cat-slope}]\label{thm:intro-cat-slope}
For a catty-corner curve $\mu\colon \R \to \R^I$, there is a semiorthogonal decomposition
\[
  D^b\Coh_T(\mathcal{Y}_{\mathbf{v}}^{\ov{Q}})
  = \Bigl\langle H_{\mathbf{v}_\bullet}^{\mathcal{Y},\mathrm{int}}
    \bigl(\mathcal{S}_{\mu(t_\bullet),\mathbf{v}_\bullet}^{\mathrm{ext}}\bigr)
    \Bigr\rangle_{\substack{\sum_j \mathbf{v}_j = \mathbf{v},\; \mathbf{v}_j \neq \mathbf{0}\\
                            t_1 < \dots < t_k}},
\]
where each iterated twisted Hall functor is fully faithful on its displayed source and zero
components are omitted. Every object admits a finite filtration ordered from left to right by
decreasing energy
\[
  \mathcal{E}(\mathbf{v}_\bullet, t_\bullet)
  = \sum_{j,i} v_{j,i} \left(t_j \mu_i(t_j) - \int_0^{t_j} \mu_i(s)\,ds\right),
\]
with $\RHom(\text{right},\text{left}) = 0$. Distinct components of equal energy are mutually
orthogonal. For $\mathbf{v} = \mathbf{0}$, the empty partition gives $D^b\Coh_T(\pt)$.
\end{theorem}

For each $\mathbf{m} \in \R^I$, Lemma~\ref{lem:external-windows} shows that the inclusion
$\mathcal{S}_{\mathbf{m},\mathbf{v}} \hookrightarrow D^b\Coh_T(\mathcal{Y}_{\mathbf{v}}^{\ov{Q}})$
induces a split injection on $K_0$. Its image
$\mathcal{B}_{\mathbf{m},\mathbf{v}}^{\mathrm{win}} \cong K_0(\mathcal{S}_{\mathbf{m},\mathbf{v}})$
assembles into a graded submodule
$\mathcal{B}_{\mathbf{m}}^{\mathrm{win}} = \bigoplus_{\mathbf{v}\in\N^I} \mathcal{B}_{\mathbf{m},\mathbf{v}}^{\mathrm{win}}$,
which is a subalgebra of $\mathcal{A}_Q^{+,\mathrm{twist}}$ by Proposition~\ref{prop:window-subalg}.
Applying the K\"unneth isomorphism to the external windows in Theorem~\ref{thm:intro-cat-slope}
produces the integral factorization.

\begin{theorem}[Theorem~\ref{thm:int-fact}]\label{thm:intro-int-fact}
Iterated twisted Hall multiplication induces an isomorphism of $R(T)$-modules
\[
  \mathop{\overrightarrow{\bigotimes}}\limits_{t\in\R} \mathcal{B}_{\mu(t)}^{\mathrm{win}}
  \xrightarrow{\;\;*_{\mathrm{int}}\;\;}
  \mathcal{A}_Q^{+,\mathrm{twist}},
\]
with factors ordered by increasing $t$ and finite support away from the unit.
\end{theorem}

Over $\Frac R(T)$, the shuffle character map identifies each window factor
$\mathcal{B}_{\mathbf{m},\mathbf{v}}^{\mathrm{win}} \otimes_{R(T)} \Frac R(T)$ with the
corresponding shuffle slope space (Corollary~\ref{cor:shuffle-id}). On homogeneous classes of
dimensions $\mathbf{u},\mathbf{v}$, twisted multiplication corresponds to Negu\c{t}'s shuffle
product $\star$ multiplied by the explicit unit bicharacter $C(\mathbf{u},\mathbf{v}) \in R(T)^\times$
of Lemma~\ref{lem:bicharacter}.

%whenever $Q$ has a non-loop arrow, $C$ is non-symmetric and cannot be removed by rescaling homogeneous pieces. Integrally, the character image of each window equals the intersection of the ambient character image with the slope bounds(Remark~\ref{rem:integral-intersection}).
%

\subsection{Organization of the paper}

Section~\ref{sec:prelim} sets our conventions for twisted Hall induction, dimensional
reduction, and quasi-BPS windows, and proves the transfer lemma for semiorthogonal
decompositions of graded matrix factorizations (Lemma~\ref{lem:transfer}).
Section~\ref{sec:kunneth} proves the spectrum-level K\"unneth theorem for the incidence stack by
refined Jordan stratification and deduces the preprojective K\"unneth isomorphism.
Section~\ref{sec:slope} defines the slope windows, establishes their closure under $*_{\mathrm{int}}$,
constructs the catty-corner semiorthogonal decomposition, deduces the integral factorization
over $R(T)$, and computes the shuffle comparison.

\section*{Acknowledgements}
The authors would like to thank Tudor P\u{a}durariu for helpful discussions and valuable comments on preprojective $K$-theoretic Hall algebras, quasi-BPS categories, and shuffle algebras. Part of this work was carried out during the second author's visit to the Shanghai Institute for Mathematics and Interdisciplinary Sciences (SIMIS), whose hospitality and stimulating research environment are gratefully acknowledged.

\section*{Declaration of Generative AI and AI-assisted Technologies}
During the preparation of this work, the authors used generative AI tools solely to improve readability, language clarity, \LaTeX{} formatting, and Lean formalization. All mathematical statements, proofs, and arguments were conceived, verified, and written by the authors, who take full responsibility for the content of the publication.

\section*{Data Availability Statement}
An accompanying Lean~4 formalization of the proof in this paper is publicly available at \url{https://github.com/Tian-qing-Zhu/kunneth-twisted-hall-lean4}.

\section{Preprojective stacks, dimensional reduction, and graded windows}\label{sec:prelim}

\subsection{The twisted preprojective \texorpdfstring{$K$}{K}-theoretic Hall algebra}

Keep $Q = (I,E)$ and $\mathbf{v} \in \N^I$ as in Section~1, with fixed spaces $V_i$ of dimension
$v_i$, gauge group $G_{\mathbf{v}} = \prod_{i\in I} \GL(V_i)$, and Lie algebra
$\mathfrak{g}_{\mathbf{v}} = \bigoplus_{i\in I} \End(V_i)$. The representation stack of the
doubled quiver is $\mathcal{X}_{\mathbf{v}}^{\ov{Q}} = [\Rep_{\ov{Q}}(\mathbf{v})/G_{\mathbf{v}}]$,
where
\[
  \Rep_{\ov{Q}}(\mathbf{v})
  = \bigoplus_{e:i\to j} \bigl(\Hom(V_i, V_j) \oplus \Hom(V_j, V_i)\bigr),
  \qquad
  g \cdot (X_e, Y_{e^*}) = (g_j X_e g_i^{-1},\, g_i Y_{e^*} g_j^{-1}).
\]
Identifying $\mathfrak{g}_{\mathbf{v}}^*$ with $\mathfrak{g}_{\mathbf{v}}$ via the trace
pairing, the moment map $\mu_{\mathbf{v}}\colon \Rep_{\ov{Q}}(\mathbf{v}) \to \mathfrak{g}_{\mathbf{v}}^*$
has components
\[
  \mu_{\mathbf{v}}(X,Y)_i
  = \sum_{e:t(e)=i} X_e Y_{e^*} - \sum_{e:s(e)=i} Y_{e^*} X_e,
\]
where $s(e)$ and $t(e)$ denote the source and target of $e$.

\begin{definition}\label{def:preproj}
The \emph{derived preprojective stack} (or \emph{derived moment fibre}) is
\begin{equation}\label{eq:preproj-stack}
  \mathcal{Y}_{\mathbf{v}}^{\ov{Q}}
  := \Bigl[\bigl(\Rep_{\ov{Q}}(\mathbf{v}) \times_{\mathfrak{g}_{\mathbf{v}}^*}^{\mathbf{R}} \{0\}\bigr)
     \big/ G_{\mathbf{v}}\Bigr].
\end{equation}
\end{definition}

The coefficient torus $T = \C_q^* \times \prod_{e\in E} \C_{t_e}^*$ acts on
$\Rep_{\ov{Q}}(\mathbf{v})$ by
\begin{equation}\label{eq:torus-action}
  \bigl(q,(t_e)\bigr) \cdot (X_e, Y_{e^*}) = \bigl(t_e^{-1} X_e,\, t_e q^{-1} Y_{e^*}\bigr),
\end{equation}
so $\mu_{\mathbf{v}}$ takes values in $q^{-1}\mathfrak{g}_{\mathbf{v}}^*$. Write
$K_T(\mathcal{Y}_{\mathbf{v}}^{\ov{Q}}) = K_0(D^b\Coh_T(\mathcal{Y}_{\mathbf{v}}^{\ov{Q}}))$ and
$\mathcal{A}_Q^+ = (\bigoplus_{\mathbf{v}\in\N^I} K_T(\mathcal{Y}_{\mathbf{v}}^{\ov{Q}}), *)$,
with $*$ induced by categorical Hall induction~\cite{CG97,VV22,Pad24}.

For $\mathbf{v}_1, \mathbf{v}_2 \in \N^I$, the two-step Hall correspondence parametrizes a
representation together with an invariant subrepresentation. Its morphisms take the associated
graded and forget the flag:
\[
  \mathcal{Y}_{\mathbf{v}_1}^{\ov{Q}} \times \mathcal{Y}_{\mathbf{v}_2}^{\ov{Q}}
  \xleftarrow{\;\;a\;\;}
  \bigl(\mathcal{Y}_{\mathbf{v}_1+\mathbf{v}_2}^{\ov{Q}}\bigr)^{\lambda \ge 0}
  \xrightarrow{\;\;b\;\;}
  \mathcal{Y}_{\mathbf{v}_1+\mathbf{v}_2}^{\ov{Q}}.
\]
Here $\lambda$ acts with weight $1$ on the subblock and weight $0$ on the quotient, and the
moment equations in the flag-preserving endomorphisms are imposed in the derived sense. Since
$a$ is quasi-smooth (hence of finite Tor-amplitude) and $b$ is representable and proper
\cite{VV22,Pad24}, both $La^*$ and $Rb_*$ preserve bounded coherent complexes. For a
subrepresentation $V'$ of dimension $\mathbf{v}_1$ and quotient $V''$ of dimension
$\mathbf{v}_2$, define the \emph{twisted determinant line}
\begin{equation}\label{eq:twisted-det}
\begin{gathered}
  U = \bigoplus_i \Hom(V''_i, V'_i),
  \qquad
  B = \bigoplus_{e:i\to j} t_e^{-1}\Hom(V''_i, V'_j),\\
  \mathcal{L}_{\mathbf{v}_1,\mathbf{v}_2}^{\mathrm{int}}
  = \det(U) \otimes \det(B)^{-1}[r-s],
  \qquad r = \rk\,U,\quad s = \rk\,B.
\end{gathered}
\end{equation}
twisted categorical Hall induction is
$H^{\mathcal{Y},\mathrm{int}}(-) = Rb_*(\mathcal{L}_{\mathbf{v}_1,\mathbf{v}_2}^{\mathrm{int}} \otimes La^*(-))$,
inducing the product $*_{\mathrm{int}}$ on $K_0$.

On a three-step flag, write $\mathcal{L}_{12,3}^{\mathrm{int}}$ for the same line bundle formed
from the filtered first two blocks and the third block (pulled back to the three-step flag
stack), and similarly $\mathcal{L}_{1,23}^{\mathrm{int}}$. Multiplicativity of determinants
along the induced filtrations of vertex and arrow Hom bundles yields
\[
  \mathcal{L}_{1,2}^{\mathrm{int}} \otimes \mathcal{L}_{12,3}^{\mathrm{int}}
  \simeq \mathcal{L}_{1,2}^{\mathrm{int}} \otimes \mathcal{L}_{1,3}^{\mathrm{int}}
         \otimes \mathcal{L}_{2,3}^{\mathrm{int}}
  \simeq \mathcal{L}_{2,3}^{\mathrm{int}} \otimes \mathcal{L}_{1,23}^{\mathrm{int}},
\]
with cohomological shifts matching by bilinearity of $r - s$. The derived fibre product of
either pair of two-step correspondences imposes the exact same block-upper-triangular moment
equations in the derived sense, so both iterated correspondences canonically identify with the
derived three-step flag stack~\cite{VV22,Pad24}. Derived base change and the projection formula
therefore identify the two composites, compatibly with further refinement. For any ordered tuple
$\mathbf{v}_\bullet = (\mathbf{v}_1, \dots, \mathbf{v}_k)$ with sum $\mathbf{v}$, the iterated
twisted Hall functor
\[
  H_{\mathbf{v}_\bullet}^{\mathcal{Y},\mathrm{int}}\colon
  D^b\Coh_T\Bigl(\prod_{r=1}^k \mathcal{Y}_{\mathbf{v}_r}^{\ov{Q}}\Bigr)
  \longrightarrow D^b\Coh_T(\mathcal{Y}_{\mathbf{v}}^{\ov{Q}})
\]
coincides with the single $k$-step flag correspondence twisted by
$\bigotimes_{a < b} \mathcal{L}_{\mathbf{v}_a,\mathbf{v}_b}^{\mathrm{int}}$. A zero block has
$U = B = 0$. This yields the unital associative $R(T)$-algebra $\mathcal{A}_Q^{+,\mathrm{twist}}$.

\subsection{Dimensional reduction}\label{sec:dim-red}

The tripled quiver $\wt{Q}$ adjoins a loop $\omega_i$ at each vertex $i \in I$ of $\ov{Q}$, so
$\Rep_{\wt{Q}}(\mathbf{v}) = \Rep_{\ov{Q}}(\mathbf{v}) \oplus \mathfrak{g}_{\mathbf{v}}$ and
$\mathcal{X}_{\mathbf{v}}^{\wt{Q}} = [\Rep_{\wt{Q}}(\mathbf{v})/G_{\mathbf{v}}]$.

\begin{definition}\label{def:potential}
The \emph{canonical cubic potential} and its trace are
\[
  W = \sum_{e\in E} \bigl(\omega_{t(e)} e e^* - \omega_{s(e)} e^* e\bigr)
      \in \C\wt{Q}/[\C\wt{Q},\C\wt{Q}],
  \qquad
  f_W = \Tr\,W = \sum_{i\in I} \Tr\bigl(\omega_i \mu_{\mathbf{v}}(X,Y)_i\bigr).
\]
\end{definition}

Let $T$ act on $\omega_i$ with weight $q$, making $f_W$ $T$-invariant. The auxiliary torus
$\C_{r_{\mathrm{gr}}}^*$ acts on $(X,Y,\omega)$ with weights $(0,0,2)$. Set
$T_{\mathrm{gr}} = \C_{r_{\mathrm{gr}}}^*/\mu_2$, $u = r_{\mathrm{gr}}^2$, and
$\wt{T} = T \times T_{\mathrm{gr}}$. The potential has effective character $u$. On the
\emph{derived potential fibre} $f_W^{-1}(0)_{\mathrm{der}}$ we work $\wt{T}$-equivariantly,
equivalently taking the summand with trivial $\mu_2$-character on the double cover
\cite[\S2.2.2]{PT26}. In the bundle model, a graded factorization has the form
\begin{equation}\label{eq:bundle-fact}
  F \xrightarrow{\;\beta\;} E \xrightarrow{\;\alpha\;} F \otimes u,
  \qquad
  \alpha\beta = f_W \Id_F,
  \qquad
  (\beta \otimes u)\alpha = f_W \Id_E,
  \qquad
  [2] \simeq (-) \otimes u,
\end{equation}
where $E$ and $F$ are equivariant for the effective torus~\cite[Section~2.6.2]{PT24}. Denote this
category by $\MF_T^{\mathrm{gr}}(\mathcal{X}_{\mathbf{v}}^{\wt{Q}}, f_W)$ and its Grothendieck
group by $K_T(\mathcal{X}_{\mathbf{v}}^{\wt{Q}}, f_W)$. Products of stacks with potential use
the diagonal $T$-action, one common $T_{\mathrm{gr}}$, and the sum of the potentials.

On $\mathcal{X}_{\mathbf{v}}^{\ov{Q}}$, set $\mathcal{V} = q^{-1}\mathfrak{g}_{\mathbf{v}}^* \otimes \mathcal{O}$
and $s = \mu_{\mathbf{v}}$. Then
\[
  \Tot(\mathcal{V}^\vee) = \mathcal{X}_{\mathbf{v}}^{\wt{Q}},
  \qquad
  \langle s, \omega \rangle = f_W,
  \qquad
  \mathcal{O}_{\mathcal{Y}_{\mathbf{v}}^{\ov{Q}}} = \bigl(\Sym(\mathcal{V}^\vee[1]), \iota_s\bigr).
\]
By the derived-zero-locus form of Koszul duality~\cite[Theorem~2.5]{PT25}, there is an
equivalence
\begin{equation}\label{eq:koszul-eq}
  \Theta\colon
  D^b\Coh_T(\mathcal{Y}_{\mathbf{v}}^{\ov{Q}})
  \xrightarrow{\;\sim\;}
  \MF_T^{\mathrm{gr}}(\mathcal{X}_{\mathbf{v}}^{\wt{Q}}, f_W).
\end{equation}
For the regular-section theorem and its hypotheses see~\cite[Theorem~3.6 and Remark~3.7]{Isik13},
and for equivariant dimensional reduction see~\cite{Hir17}. The derived moment fibre matters
here because $\sum_i \Tr\,\mu_{\mathbf{v}}(X,Y)_i = 0$. Suppressing $\mathbf{v}$, the kernel for
$\Theta$ is
\[
  \mathcal{K} = \mathcal{O}_{\mathcal{Y}} \otimes_{\mathcal{O}_{\mathcal{X}^{\ov{Q}}}}
                \mathcal{O}_{\mathcal{X}^{\wt{Q}}},
  \qquad
  d_{\mathcal{K}} = \iota_s + \omega \wedge (-),
  \qquad
  d_{\mathcal{K}}^2 = \langle s, \omega \rangle.
\]
Tensoring over $\mathcal{O}_{\mathcal{Y}}$ with $\mathcal{K}$ induces an $R(T)$-linear
isomorphism on $K_0$. On a finite product of stacks equipped with the direct sum of the
sections, the sum of the potentials, diagonal torus $T$, and one common torus $T_{\mathrm{gr}}$, the
exterior algebra of a direct sum is the graded tensor product of the exterior algebras and its
Koszul differential is the signed sum of the factor differentials. Hence the Koszul kernel for
the product is the external product of the factor kernels, so $\Theta$ intertwines external
products of coherent complexes with graded tensor products of matrix factorizations.

For a cocharacter $\lambda$ of $G_{\mathbf{v}}$ with Levi subgroup $L_\lambda$, the fixed-loci stacks
$(\mathcal{Y}_{\mathbf{v}}^{\ov{Q}})^\lambda$ and $(\mathcal{X}_{\mathbf{v}}^{\wt{Q}})^\lambda$
are products on the Levi blocks. Let $H_\lambda^{\mathcal{Y}}$ and $H_\lambda^{\mathcal{X}}$ be
the ordinary Hall functors for the attracting convention $\lambda \ge 0$, and let $\Theta_\lambda$
be the Koszul equivalence for the direct sum of the block sections. By~\cite[Proposition~2.8]{PT25},
\begin{equation}\label{eq:hall-compat}
  \Theta H_\lambda^{\mathcal{Y}} \simeq H_\lambda^{\mathcal{X}} \Theta',
\end{equation}
where, for $r_\lambda = \rk(\mathfrak{g}_{\mathbf{v}}^{\lambda > 0})$, the trace pairing gives
\begin{equation}\label{eq:theta-prime}
  \Theta'(-)
  = \Theta_\lambda(-) \otimes \det(\mathcal{V}^{\lambda > 0})^\vee[r_\lambda]
  = \Theta_\lambda(-) \otimes q^{r_\lambda}\det(\mathfrak{g}_{\mathbf{v}}^{\lambda > 0})^{-1}[r_\lambda].
\end{equation}

\subsection{Quasi-BPS categories and critical windows}

We follow the window conventions of~\cite{PT25,Pad23-2} (see also~\cite{BFK19,SVdB17,HLS20}).
Let $T_{\mathbf{v}} \subset G_{\mathbf{v}}$ be the diagonal torus, $W_{\mathbf{v}}$ its Weyl
group, and $\beta_a^i$ ($1 \le a \le v_i$) its standard weights. Write
$M(\mathbf{v}) = \bigoplus_{i,a} \Z \beta_a^i$ and $N(\mathbf{v}) = \Hom(M(\mathbf{v}), \Z)$.
A weight is \emph{dominant} if its coordinates are nondecreasing at each vertex. A cocharacter
is \emph{antidominant} if its coordinates are nonincreasing at each vertex. For a representation
$V$, write $V^\lambda$ and $V^{\lambda > 0}$ for its zero- and positive-weight spaces and
$\langle \lambda, V \rangle = \langle \lambda, \det V \rangle$. Set
\[
  \rho = \frac{1}{2}\sum_{i\in I}\sum_{1 \le a < b \le v_i} (\beta_b^i - \beta_a^i).
\]

The multiset of gauge weights of $\Rep_{\wt{Q}}(\mathbf{v})$ is
\[
  \mathcal{A}_{\mathbf{v}}
  = \bigsqcup_{e:i\to j} \bigsqcup_{\substack{1 \le a \le v_i \\ 1 \le b \le v_j}}
    \{\beta_b^j - \beta_a^i,\, \beta_a^i - \beta_b^j\}
    \;\sqcup\;
    \bigsqcup_{i\in I} \bigsqcup_{1 \le a,b \le v_i} \{\beta_b^i - \beta_a^i\},
\]
counting every occurrence, including repeated zero weights. Define
\begin{equation}\label{eq:n-lambda-P}
  n_\lambda = \langle \lambda, (\Rep_{\wt{Q}}(\mathbf{v})^\vee)^{\lambda > 0} \rangle
              - \langle \lambda, (\mathfrak{g}_{\mathbf{v}}^\vee)^{\lambda > 0} \rangle,
  \qquad
  \mathcal{P}_{\mathbf{v}} = \frac{1}{2}\sum_{\beta \in \mathcal{A}_{\mathbf{v}}} [0,\beta]
  \subset M(\mathbf{v})_{0,\R},
\end{equation}
where $M(\mathbf{v})_{0,\R}$ consists of real weights of coordinate sum zero. The adjoint
summand from the loops $\omega_i$ enters $\mathcal{P}_{\mathbf{v}}$ and cancels the Lie algebra
term in $n_\lambda$ once twisted by $\rho$ below.

\begin{definition}\label{def:quasi-bps}
Fix $\delta \in M(\mathbf{v})_{\R}^{W_{\mathbf{v}}}$. The \emph{smooth window}
$\mathbb{M}(\mathbf{v}; \delta) \subset D^b\Coh_T(\mathcal{X}_{\mathbf{v}}^{\wt{Q}})$ is the
thick subcategory generated by the vector bundles
\[
  \mathcal{O}_{\mathcal{X}_{\mathbf{v}}^{\wt{Q}}} \otimes \Gamma_{G_{\mathbf{v}}}(\chi) \otimes \eta,
  \qquad \chi + \rho - \delta \in \mathcal{P}_{\mathbf{v}},
\]
where $\Gamma_{G_{\mathbf{v}}}(\chi)$ is irreducible of dominant integral highest weight $\chi$
and $\eta$ ranges over the characters of $T$. In the $\wt{T}$-equivariant category, the same
window is generated by all $\wt{T}$-character twists of these bundles. Its \emph{quasi-BPS
category} $\mathbb{S}(\mathbf{v};\delta) = \MF_T^{\mathrm{gr}}(\mathbb{M}(\mathbf{v};\delta), f_W)$
is the thick subcategory generated by graded factorizations whose two terms are direct sums of
those bundles.
\end{definition}

By~\cite[Lemma~2.10]{PT25}, the highest-weight condition $\chi + \rho - \delta \in \mathcal{P}_{\mathbf{v}}$
is equivalent to requiring every $T_{\mathbf{v}}$-weight $\gamma$ of $\Gamma_{G_{\mathbf{v}}}(\chi)$
to satisfy, for every $\lambda \in N(\mathbf{v})$,
\begin{equation}\label{eq:all-weight-cond}
  -\frac{1}{2}n_\lambda \le \langle \lambda, \gamma - \delta \rangle \le \frac{1}{2}n_\lambda.
\end{equation}

More generally, let $X$ be a smooth quotient of a representation by a reductive gauge group, let
$f$ be a potential of character $u$ on $X$, let $i\colon X_0 \to X$ be its derived potential
fibre $X \times_{\Aff^1}^{\mathbf{R}} \{0\}$, and let $\mathcal{A} \subset \Perf_{\wt{T}}(X)$
be a smooth window as above. Put
\[
  \mathcal{A}_0 = \{E \in D^b\Coh_{\wt{T}}(X_0) \mid Ri_* E \in \mathcal{A}\},
  \qquad
  \mathcal{A}_0^{\mathrm{perf}} = \mathcal{A}_0 \cap \Perf_{\wt{T}}(X_0).
\]
By~\cite[Section~2.6.2 and Lemma~2.4]{PT24}, the critical window is the thick closure of the
image of $\mathcal{A}_0 / \mathcal{A}_0^{\mathrm{perf}}$ in the idempotent-completed ambient
singularity category $\MF_T^{\mathrm{gr}}(X,f)$ (we always take idempotent completions after
Verdier quotients). For containment it therefore suffices to check bundle generators and pass to
cones and retracts. When $f = 0$, the derived potential fibre is
$X_0 = \Spec_X(\mathcal{O}_X[\epsilon])$ with $\deg \epsilon = -1$, $d\epsilon = 0$, and
$T_{\mathrm{gr}}$-character $u^{-1}$. Under the derived Orlov equivalence~\cite{Pre11,Isik13,Hir17},
the image of any $E \in \mathcal{A}_0$ in $\MF_T^{\mathrm{gr}}(X,0)$ is built from shifts of
$Ri_* E \in \mathcal{A}$, realized by trivial bundle factorizations $0 \to E' \to 0$, so the
singularity-category description coincides with the bundle-factorization window in this case as
well.

Explicitly, in a trivialization of the potential line, the two-term coherent lift of the bundle
factorization~\eqref{eq:bundle-fact} to $X_0$ is the complex $[E \xrightarrow{\alpha} F \otimes u]$
placed in degrees $-1, 0$, with differential $d = \alpha$ and degree $-1$ Koszul action
$\epsilon$ given by $\beta\colon (F \otimes u) \otimes u^{-1} = F \to E$ and zero on
$E \otimes u^{-1}$. The factorization identities yield $d\epsilon + \epsilon d = f$ (also when
$f = 0$).

\subsection{Semiorthogonal decompositions and the transfer lemma}

We write $\mathbb{T} = \langle \mathbb{A}_i \rangle_{i \in J}$ when every object of $\mathbb{T}$
admits a finite semiorthogonal filtration whose graded pieces lie in the full triangulated
subcategories $\mathbb{A}_i$. Our convention for the component relation $\mathcal{O}$ on
distinct indices is
\[
  (i,j) \in \mathcal{O} \implies \RHom(\mathbb{A}_j, \mathbb{A}_i) = 0,
\]
with every pair of distinct indices comparable in at least one direction and the strict part of
$\mathcal{O}$ acyclic on every finite set of components appearing in a filtration. Mutually
orthogonal components may be interchanged. This relation $\mathcal{O}$ is opposite to
\cite[(1.12)]{PT25}.

In the following transfer lemma we work with the canonical stable $\infty$-categorical (or dg)
enhancements of the coherent derived categories. Set $S = [\Aff^1/\wt{T}]$, where $\Aff^1$ is
the potential line of character $u$. For smooth quotients $Z_\alpha, X$ of representations by
reductive gauge groups, equipped with potentials $f_\alpha, f$ of character $u$, write
$i_\alpha\colon Z_{\alpha,0} \to Z_\alpha$ and $i\colon X_0 \to X$ for their derived potential
fibres.

\begin{lemma}[Graded windows and Hall induction]\label{lem:transfer}
Consider a $\wt{T}$-equivariant correspondence
\[
  Z_\alpha \xleftarrow{\;a_\alpha\;} S_\alpha \xrightarrow{\;b_\alpha\;} X
\]
with $a_\alpha$ smooth, $b_\alpha$ representable, proper, and quasi-smooth, and
$a_\alpha^* f_\alpha = b_\alpha^* f$. Let
$H_\alpha = Rb_{\alpha*}(\mathcal{L}_\alpha \otimes La_\alpha^*(-))$ for an equivariant twisted
line bundle $\mathcal{L}_\alpha$ on $S_\alpha$, and let $H_{\alpha,0}$ be its pullback to the
derived potential fibres. Then $H_\alpha$ is $\Perf(S)$-linear, and
\begin{equation}\label{eq:transfer-bc}
  Ri_* H_{\alpha,0} E \simeq H_\alpha R(i_\alpha)_* E,
  \qquad
  Li^* H_\alpha M \simeq H_{\alpha,0} Li_\alpha^* M.
\end{equation}
In particular, for smooth windows $\mathcal{W}_\alpha \subset \Perf_{\wt{T}}(Z_\alpha)$ and
$\mathcal{A} \subset \Perf_{\wt{T}}(X)$, the containment $H_\alpha(\mathcal{W}_\alpha) \subset \mathcal{A}$
implies containment of the corresponding critical windows.

Suppose further that $H_\alpha\colon \mathcal{W}_\alpha \xrightarrow{\sim} \mathcal{A}_\alpha$
identifies the source windows with the components of a $\Perf(S)$-linear semiorthogonal
decomposition of $\Perf_{\wt{T}}(X)$, that each $\mathcal{W}_\alpha$ is itself a component of
such a decomposition on $Z_\alpha$, and that every smooth object on either side belongs to a
finite subdecomposition stable under $\wt{T}$-character twists. Then the functors $H_{\alpha,0}$
induce fully faithful embeddings on the critical windows, and their images form a
semiorthogonal decomposition of $\MF_T^{\mathrm{gr}}(X,f)$ in the same order, with finite
filtrations.
\end{lemma}

\begin{proof}
Because $a_\alpha^* f_\alpha = b_\alpha^* f$, the projection formula makes $H_\alpha$
$\Perf(S)$-linear, and the two derived pullbacks of the zero fibre $B\wt{T} \hookrightarrow S$ to
$S_\alpha$ agree. Derived base change along the smooth map $a_\alpha$ yields the first identity
of~\eqref{eq:transfer-bc}, and proper derived base change along $i$ yields the second, with the
projection formula incorporating $\mathcal{L}_\alpha$. Since the base change of $b_\alpha$ is
proper and of finite Tor-amplitude, $H_{\alpha,0}$ preserves perfect complexes. The first
identity of~\eqref{eq:transfer-bc} gives $H_{\alpha,0}(\mathcal{W}_{\alpha,0}) \subset \mathcal{A}_0$,
hence containment on the thick closures of their images in the singularity quotient.

For full faithfulness and the semiorthogonal decomposition, use the derived zero-fibre formalism
of~\cite{Pre11} and the graded kernel description of~\cite[(2.14), proof of Proposition~2.5]{PT24}.
The stack $S$ is perfect, $B\wt{T} \to S$ is a representable closed immersion, and $[X/\wt{T}]$
is smooth and Noetherian. The relative kernel theorem~\cite[Theorem~1.1.3]{BZNP17} therefore
gives an equivalence
\[
  D^b\Coh_{\wt{T}}(X_0)
  \simeq \Fun_{\Perf(S)}^{\mathrm{ex}}\bigl(\Perf(B\wt{T}),\, \Perf_{\wt{T}}(X)\bigr),
  \qquad
  E \longmapsto \Phi_E,
  \quad
  \Phi_E(V) = Ri_*(E \otimes V|_{X_0}).
\]
For any character $\eta$ of $\wt{T}$, $\Phi_E(\eta) = Ri_* E \otimes \eta$. Characters generate
$\Perf(B\wt{T})$, so for each component $\mathcal{A}$,
\[
  \mathcal{A}_0 \simeq \Fun_{\Perf(S)}^{\mathrm{ex}}\bigl(\Perf(B\wt{T}),\, \mathcal{A}\bigr).
\]
A finite subdecomposition of $\Perf_{\wt{T}}(X)$ containing $Ri_* E$ and stable under
$\wt{T}$-character twists contains the image of $\Phi_E$. Since $\wt{T}$-character twists
thickly generate $\Perf(S) = \Perf_{\wt{T}}(\Aff^1)$, this finite subdecomposition is
$\Perf(S)$-linear. Because $\Perf(S)$ is rigid symmetric monoidal, the left and right adjoints
of the $\Perf(S)$-linear component inclusions---and hence the component projection functors of the
finite subdecomposition---are canonically $\Perf(S)$-linear in the enhanced setting.
Postcomposing $\Phi_E$ with these projections yields a finite semiorthogonal filtration of $E$
in the kernel category.

The same description applies on $Z_\alpha$. Pulling back along $a_{\alpha,0}$ and pushing
forward along $b_{\alpha,0}$ commute with tensoring by every $V \in \Perf(B\wt{T})$. By the
first identity of~\eqref{eq:transfer-bc}, we obtain an equivalence of $\Perf(S)$-linear
functors $\Phi_{H_{\alpha,0} E} \simeq H_\alpha \circ \Phi_E$, and therefore an equivalence
$H_{\alpha,0}\colon \mathcal{W}_{\alpha,0} \xrightarrow{\sim} \mathcal{A}_{\alpha,0}$.

To match the perfect subcategories, observe that for $M \in \mathcal{A}_\alpha$ the Koszul
triangle gives
\[
  Ri_* Li^* M \simeq \Cone\bigl(M \otimes u^{-1} \xrightarrow{\;f\;} M\bigr) \in \mathcal{A}_\alpha.
\]
Hence $Li^*$ carries a smooth component filtration of any object of $\Perf_{\wt{T}}(X)$ to the
coherent component filtration of its pullback. Because $X_0$ is derived affine before
quotienting by a reductive group, restrictions of equivariant representation bundles compactly
generate $\mathrm{QC}_{\wt{T}}(X_0)$ and therefore thickly generate $\Perf_{\wt{T}}(X_0)$.
Projecting onto the $\alpha$-component yields
\[
  \mathcal{A}_{\alpha,0}^{\mathrm{perf}} = \thick\{Li^* M : M \in \mathcal{A}_\alpha\}.
\]
The same formula on $Z_\alpha$ together with the second identity of~\eqref{eq:transfer-bc}
shows that $H_{\alpha,0}$ restricts to an equivalence
$\mathcal{W}_{\alpha,0}^{\mathrm{perf}} \xrightarrow{\sim} \mathcal{A}_{\alpha,0}^{\mathrm{perf}}$.
The projections therefore descend to the Verdier quotient, where $H_{\alpha,0}$ identifies the
$\alpha$-component with $\mathcal{W}_{\alpha,0}/\mathcal{W}_{\alpha,0}^{\mathrm{perf}}$.
Passing to thick closures in the idempotent-completed ambient quotient---using that finite
semiorthogonal extensions of idempotent-complete components are closed under retracts---gives
the asserted critical windows and their finite filtrations. Because the fibre used throughout is
derived, the argument applies equally when a block potential vanishes.
\end{proof}

\section{The K\"unneth isomorphism}\label{sec:kunneth}

We compare the two cuts of the canonical cubic potential on Grothendieck groups and establish
the spectrum-level K\"unneth property for the incidence cut by stratifying along simultaneous
Jordan data.

\subsection{Connective equivariant \texorpdfstring{$K$}{K}-theory}

Throughout this section we retain the full coefficient torus
\[
  T = \C_q^* \times \prod_{e\in E} \C_{t_e}^*,
  \qquad
  A_T = K(\Rep(T)),
  \qquad
  \pi_0 A_T = R(T) = \Z[q^{\pm 1}, t_e^{\pm 1} \mid e \in E],
\]
for compatibility with Section~\ref{sec:slope}. In fact, the arrow factors $\C_{t_e}^*$ act
trivially on the endomorphism base $\mathfrak{g}_{\mathbf{v}}$ and are untouched by the
regrading of Section~\ref{sec:dim-red-incidence}, so only the $\C_q^*$-factor is used in this
section.

For a quotient stack $\mathcal{M} = [Y/\wh{G}] \to BT$ induced by a homomorphism $\wh{G} \to T$,
where $Y$ is a finite-type complex scheme and $\wh{G}$ is a complex linear algebraic group,
write
\[
  \mathbf{K}(\mathcal{M}) = K\bigl(D^b\Coh(\mathcal{M})\bigr),
  \qquad
  \mathbf{K}_T(\mathcal{X}) = \mathbf{K}([\mathcal{X}/T]),
  \qquad
  K_T(\mathcal{X}) = \pi_0 \mathbf{K}_T(\mathcal{X})
\]
for a quotient $T$-stack $\mathcal{X}$. Here $K$ denotes connective algebraic $K$-theory of the
canonical stable enhancement~\cite{Qui73,BGT13}. The pullback from $BT$ and tensor product endow
$\mathbf{K}(\mathcal{M})$ with an $A_T$-module structure. By the bounded coherent $t$-structure
and the theorem of the heart~\cite[Theorem~6.1]{Bar15},
\[
  \mathbf{K}(\mathcal{M}) \simeq K\bigl(\Coh_{\wh{G}}(Y)\bigr),
  \qquad
  \mathbf{K}(t_0\mathcal{M}) \xrightarrow{\;\sim\;} \mathbf{K}(\mathcal{M}),
\]
where the second equivalence applies to our derived zero loci (whose Koszul structure sheaves
have bounded cohomology, so truncation pushforward identifies the hearts of the bounded
coherent $t$-structures). Because $t_0(\mathcal{M}_1 \times \mathcal{M}_2) = t_0\mathcal{M}_1 \times t_0\mathcal{M}_2$
over $\C$, these pushforwards commute with external products.

\begin{definition}\label{def:test-stack}
Let $\mathcal{M} = [Y/\wh{G}] \to BT$ be as above. A \emph{test stack} is a quotient stack
$\mathcal{W} = [W/G']$, where $W$ is a finite-type complex scheme equipped with commuting
actions of $T$ and a complex linear algebraic group $G'$, with associated $BT$-stack
$[\mathcal{W}/T] = [W/(T \times G')] \to BT$. The fibre product over $BT$ identifies canonically
with
\[
  \mathcal{M} \times_{BT} [\mathcal{W}/T]
  \cong \bigl[(Y \times W)/\bigl(\wh{G} \times_T (T \times G')\bigr)\bigr]
  \cong \bigl[(Y \times W)/(\wh{G} \times G')\bigr],
\]
where $\wh{G} \times G'$ acts on $Y$ via $\wh{G}$ and on $W$ via $(\wh{G} \to T) \times \Id_{G'}$.
When $\mathcal{M} = [\mathcal{X}/T] = [X/(T \times G)]$, this fibre product is simply
$[(\mathcal{X} \times \mathcal{W})/T]$ with the diagonal $T$-action.
\end{definition}

External tensor product over $\C$ followed by exact restriction along the subgroup inclusion
$\wh{G} \times G' \hookrightarrow \wh{G} \times T \times G'$ (pullback along the diagonal
$BT \to BT \times BT$) lands in $D^b\Coh(\mathcal{M} \times_{BT} [\mathcal{W}/T])$. It is exact
in each variable and balanced over $\Perf(BT)$. The lax symmetric monoidal structure of
$K$-theory~\cite{BGT14} therefore yields a morphism of $A_T$-modules
\begin{equation}\label{eq:kunneth-map}
  \kappa_{\mathcal{M},\mathcal{W}}\colon
  \mathbf{K}(\mathcal{M}) \otimes_{A_T}^{\mathbb{L}} \mathbf{K}_T(\mathcal{W})
  \longrightarrow
  \mathbf{K}\bigl(\mathcal{M} \times_{BT} [\mathcal{W}/T]\bigr).
\end{equation}
We say that $\mathcal{M} \to BT$ (or $\mathcal{X}$, when $\mathcal{M} = [\mathcal{X}/T]$)
satisfies the \emph{universal spectrum K\"unneth property} if $\kappa_{\mathcal{M},\mathcal{W}}$
is an equivalence for every test stack $\mathcal{W}$.

\subsection{Permanence properties and connectivity}

\begin{lemma}\label{lem:permanence}
For quotient stacks over $BT$, the universal spectrum K\"unneth property satisfies:
\begin{enumerate}[label=\textup{(\arabic*)}]
\item Let $i\colon \mathcal{Z} \hookrightarrow \mathcal{M}$ be a closed substack over $BT$ with
      open complement $j\colon \mathcal{U} \hookrightarrow \mathcal{M}$. If any two of
      $\mathcal{Z}, \mathcal{M}, \mathcal{U}$ satisfy the property, then so does the third.
\item If $\mathcal{M}$ admits a finite closed filtration over $BT$ whose successive strata
      satisfy the property, or is a finite disjoint union of open-and-closed substacks over $BT$
      satisfying the property, then $\mathcal{M}$ satisfies the property.
\item A vector bundle $\mathcal{E} \to \mathcal{M}$ (with the induced morphism to $BT$)
      satisfies the property if and only if $\mathcal{M}$ does.
\end{enumerate}
\end{lemma}

\begin{proof}
Fix a test stack $\mathcal{W}$ and write $\mathcal{M} \times_T \mathcal{W} = \mathcal{M} \times_{BT} [\mathcal{W}/T]$.
Since $j^*\colon K_0(\mathcal{M}) \to K_0(\mathcal{U})$ is surjective (every coherent sheaf on
an open subscheme extends to a coherent sheaf on the ambient scheme), equivariant localization
\cite[Theorem~2.7]{Tho87} yields a cofibre sequence of connective spectra
\[
  \mathbf{K}(\mathcal{Z}) \xrightarrow{\;i_*\;} \mathbf{K}(\mathcal{M})
  \xrightarrow{\;j^*\;} \mathbf{K}(\mathcal{U}).
\]
Both functors and the null composition are $\Perf(BT)$-linear, and the forgetful functor from
$A_T$-modules to spectra preserves colimits and detects equivalences, so this is a cofibre
sequence of $A_T$-modules. External product maps this sequence tensored with
$\mathbf{K}_T(\mathcal{W})$ to the localization sequence of
$\mathcal{Z} \times_T \mathcal{W} \subset \mathcal{M} \times_T \mathcal{W}$. Two-out-of-three
proves~(1). The induction along the filtration (or over disjoint components) proves~(2). For a
vector bundle $p\colon \mathcal{E} \to \mathcal{M}$, equivariant homotopy invariance
\cite[Theorem~4.1]{Tho87} makes both $p^*$ and $(p \times_T \Id)^*$ equivalences, and the
identity $(p \times_T \Id)^* \kappa_{\mathcal{M},\mathcal{W}} = \kappa_{\mathcal{E},\mathcal{W}}(p^* \otimes \Id)$
proves~(3).
\end{proof}

\begin{lemma}\label{lem:pi0-tensor}
Let $A$ be a connective commutative ring spectrum and let $M, N$ be connective $A$-modules. The
canonical map induced by the lax monoidal functor $\pi_0$,
\begin{equation}\label{eq:pi0-iso}
  \beta_{M,N}\colon
  \pi_0(M) \otimes_{\pi_0(A)} \pi_0(N)
  \xrightarrow{\;\sim\;}
  \pi_0\bigl(M \otimes_A^{\mathbb{L}} N\bigr),
\end{equation}
is a natural isomorphism.
\end{lemma}

\begin{proof}
Choose a free $A$-module $F_0 \to M$ surjective on $\pi_0$, and a free $A$-module $F_1$ mapping
onto its fibre surjectively on $\pi_0$. Both successive fibres are connective. Since tensoring
with $N$ preserves connectivity~\cite[Corollary~7.2.1.23]{Lur17},
\[
  \pi_0\bigl(M \otimes_A^{\mathbb{L}} N\bigr)
  = \coker\Bigl(\pi_0\bigl(F_1 \otimes_A^{\mathbb{L}} N\bigr)
                \longrightarrow
                \pi_0\bigl(F_0 \otimes_A^{\mathbb{L}} N\bigr)\Bigr).
\]
For any free $A$-module $F$, $\pi_0(F \otimes_A^{\mathbb{L}} N) = \pi_0 F \otimes_{\pi_0 A} \pi_0 N$.
Because $\pi_0 F_1 \to \pi_0 F_0 \to \pi_0 M \to 0$ is exact, the resulting isomorphism is
$\beta_{M,N}$.
\end{proof}

\subsection{Dimensional reduction and the incidence stack}\label{sec:dim-red-incidence}

Recall the tripled quiver $\wt{Q}$ and its canonical cubic potential $W$ from
Definition~\ref{def:potential}, with $T$-action~\eqref{eq:torus-action} extended by
$\omega_i \mapsto q\omega_i$. Rewriting $\Tr(W)$ in two ways,
\[
  \Tr(W) = \sum_{i\in I} \Tr\bigl(\omega_i \mu_{\mathbf{v}}(X,Y)_i\bigr)
         = \sum_{e\in E} \Tr\bigl(Y_{e^*}(\omega_{t(e)} X_e - X_e \omega_{s(e)})\bigr),
\]
exhibits its linearity in $\omega$ and in $Y$. Let $Q^l = (I, E \sqcup \{\omega_i\}_{i\in I})$
be the quiver obtained by adjoining the loops $\omega_i$ to $Q$, and define the derived
incidence locus and its quotient stack by
\[
  Z_{\mathbf{v}}^{Q^l,\mathrm{der}}
  = \{(\omega, X) : \omega_{t(e)} X_e - X_e \omega_{s(e)} = 0 \text{ for all } e\in E\}_{\mathrm{der}},
  \qquad
  \mathcal{Z}_{\mathbf{v}}^{Q^l,\mathrm{der}}
  = \bigl[Z_{\mathbf{v}}^{Q^l,\mathrm{der}}/G_{\mathbf{v}}\bigr].
\]
Put $Z_{\mathbf{v}}^{Q^l} = t_0 Z_{\mathbf{v}}^{Q^l,\mathrm{der}}$ and
$\mathcal{Z}_{\mathbf{v}}^{Q^l} = [Z_{\mathbf{v}}^{Q^l}/G_{\mathbf{v}}]$. Under the effective
grading of Section~\ref{sec:dim-red}, the $\omega$-cut and $Y$-cut assign the following
$\wt{T}$-weights to the coordinates:
\begin{center}
\begin{tabular}{@{}lcccc@{}}
\toprule
 & $X_e$ & $Y_{e^*}$ & $\omega_i$ & $\Tr\,W$ \\
\midrule
$\mathrm{gr}$  & $t_e^{-1}$ & $t_e/q$   & $qu$ & $u$ \\
$\mathrm{gr}'$ & $t_e^{-1}$ & $ut_e/q$  & $q$  & $u$ \\
\bottomrule
\end{tabular}
\end{center}
Pullback along the automorphism $(q, (t_e), u) \mapsto (qu^{-1}, (t_e), u)$ of $\wt{T}$ carries
$\mathrm{gr}$ to $\mathrm{gr}'$ while fixing $u$, hence identifies the two graded factorization
categories. Applying Koszul duality~\cite[Theorem~2.5]{PT25} to both cuts gives
\[
  D^b\Coh_T(\mathcal{Y}_{\mathbf{v}}^{\ov{Q}})
  \simeq \MF_T^{\mathrm{gr}}(\mathcal{X}_{\mathbf{v}}^{\wt{Q}}, \Tr\,W),
  \qquad
  D^b\Coh_T(\mathcal{Z}_{\mathbf{v}}^{Q^l,\mathrm{der}})
  \simeq \MF_T^{\mathrm{gr}'}(\mathcal{X}_{\mathbf{v}}^{\wt{Q}}, \Tr\,W).
\]
This regrading sends a $T$-character $q^a \prod_e t_e^{b_e}$ to $q^a \prod_e t_e^{b_e} u^{-a}$.
Since tensoring by $u^{-a}$ acts by $[-2a]$ in the 2-periodic category $\MF_T^{\mathrm{gr}}$,
the composite induces an $R(T)$-linear isomorphism on $K_0$.

By the external multiplicativity of Koszul kernels from Section~\ref{sec:dim-red}, simultaneous
regrading (for the diagonal $T$-action and one common $T_{\mathrm{gr}}$) and truncation
pushforward identify the two external products in a commutative square of $R(T)$-modules:
\begin{equation}\label{eq:kunneth-square}
\begin{tikzcd}[column sep=large, row sep=large]
  \bigotimes_{j=1}^k K_T(\mathcal{Y}_{\mathbf{v}_j}^{\ov{Q}})
  \arrow[r, "\boxtimes"]
  \arrow[d, "\sim"']
  & K_T\!\left(\prod_{j=1}^k \mathcal{Y}_{\mathbf{v}_j}^{\ov{Q}}\right)
  \arrow[d, "\sim"] \\
  \bigotimes_{j=1}^k K_T(\mathcal{Z}_{\mathbf{v}_j}^{Q^l})
  \arrow[r, "\boxtimes"']
  & K_T\!\left(\prod_{j=1}^k \mathcal{Z}_{\mathbf{v}_j}^{Q^l}\right),
\end{tikzcd}
\end{equation}
where $T$ acts diagonally on both products and both tensor products are taken over $R(T)$.

\begin{example}\label{ex:two-cuts}
Let $Q$ have two vertices with a loop $X_1\colon V_1 \to V_1$ and an arrow
$X_2\colon V_2 \to V_1$. Then $Q^l$ adjoins loops $\omega_1, \omega_2$, and
\begin{align*}
  \Tr\,W &= \Tr\bigl(\omega_1([X_1,Y_1] + X_2 Y_2)\bigr) - \Tr(\omega_2 Y_2 X_2) \\
         &= \Tr\bigl(Y_1[\omega_1, X_1]\bigr) + \Tr\bigl(Y_2(\omega_1 X_2 - X_2 \omega_2)\bigr).
\end{align*}
The $\omega$-cut imposes the moment equations $[X_1,Y_1] + X_2 Y_2 = 0$ and $Y_2 X_2 = 0$. The
$Y$-cut imposes the incidence equations $[\omega_1, X_1] = 0$ and $\omega_1 X_2 = X_2 \omega_2$.
\end{example}

\subsection{Refined Jordan stratification and the frontier condition}

Forgetting the arrows $(X_e)_{e\in E}$ defines a $(T \times G_{\mathbf{v}})$-equivariant
projection
\begin{equation}\label{eq:incidence-proj}
  \pi\colon Z_{\mathbf{v}}^{Q^l} \longrightarrow \mathfrak{g}_{\mathbf{v}}
  := \bigoplus_{i\in I} \gl(v_i),
  \qquad (\omega_i, X_e)_{i\in I,\, e\in E} \longmapsto (\omega_i)_{i\in I},
\end{equation}
which descends to a stack morphism
$\pi\colon \mathcal{Z}_{\mathbf{v}}^{Q^l} \to [\mathfrak{g}_{\mathbf{v}}/G_{\mathbf{v}}]$.
To stratify $\mathfrak{g}_{\mathbf{v}}$ so that the fibres of $\pi$ form vector bundles, we
record both the Jordan type of each $\omega_i$ and all eigenvalue coincidences across vertices.
Let $\Conf_K(\C) \subset \Aff^K$ denote the configuration space of ordered $K$-tuples of
pairwise distinct complex numbers, with $\Conf_0(\C) = \pt$.

\begin{definition}\label{def:refined-jordan}
A \emph{refined Jordan datum} for $\mathbf{v} \in \N^I$ is an array of partitions
$\boldsymbol{\tau} = (\lambda^{(i,r)})_{i\in I,\, 1\le r \le K}$ with $K \ge 0$, where
individual partitions $\lambda^{(i,r)}$ may be empty, such that
$\sum_{r=1}^K |\lambda^{(i,r)}| = v_i$ for every $i \in I$ and every column $r$ contains at
least one nonempty partition. For $\mathbf{v} = \mathbf{0}$, the unique datum is the empty
array ($K = 0$). Identifying arrays that differ by a permutation of columns, we define
\begin{equation}\label{eq:stratum-def}
  \mathfrak{g}_{\mathbf{v},\boldsymbol{\tau}}
  = \left\{ \omega = (\omega_i)_{i\in I} \in \mathfrak{g}_{\mathbf{v}} \;\middle|\;
    \begin{array}{@{}l@{}}
      \bigcup_i \Spec(\omega_i) \text{ has } K \text{ points, which can be numbered}\\
      a_1,\dots,a_K \text{ so that } \omega_i \text{ has Jordan blocks } \lambda^{(i,r)} \text{ at } a_r
    \end{array}
    \right\}.
\end{equation}
\end{definition}

Fix a refined Jordan datum $\boldsymbol{\tau}$ with $K$ columns and choose decompositions
$\C^{v_i} = \bigoplus_{r=1}^K V_{i,r}$ with $\dim V_{i,r} = |\lambda^{(i,r)}|$. Choose on each
$V_{i,r}$ a basis adapted to the nilpotent Jordan matrix $N_{\lambda^{(i,r)}} \in \gl(V_{i,r})$
(with ones on the superdiagonal), choosing matching bases whenever two columns
$(\lambda^{(i,r)})_{i\in I}$ and $(\lambda^{(i,r')})_{i\in I}$ coincide. Define the Levi
subalgebra $\mathfrak{l}_{\boldsymbol{\tau}} \subset \mathfrak{g}_{\mathbf{v}}$ and Levi
subgroup $L_{\boldsymbol{\tau}}^{\mathrm{par}} \subset G_{\mathbf{v}}$ by
\[
  \mathfrak{l}_{\boldsymbol{\tau}}
  = \bigoplus_{i\in I}\bigoplus_{r=1}^K \gl(V_{i,r}),
  \qquad
  L_{\boldsymbol{\tau}}^{\mathrm{par}} = \prod_{i,r} \GL(V_{i,r}).
\]
Ordering the slots $r = 1,\dots,K$, let
$\mathfrak{p}_{\boldsymbol{\tau}} = \mathfrak{l}_{\boldsymbol{\tau}} \oplus \mathfrak{n}_{\boldsymbol{\tau}}$
be the corresponding block upper-triangular parabolic subalgebra at every vertex, where
$\mathfrak{n}_{\boldsymbol{\tau}} = \bigoplus_i \bigoplus_{r < r'} \Hom(V_{i,r'}, V_{i,r})$,
and let $P_{\boldsymbol{\tau}} \subset G_{\mathbf{v}}$ be its parabolic subgroup. Put
\begin{equation}\label{eq:z-tau}
  \mathfrak{z}_{\boldsymbol{\tau}}
  = \bigl\{\Lambda_{\boldsymbol{\tau}}^{\mathrm{ss}}(a)
           := (\oplus_r a_r \Id_{V_{i,r}})_{i\in I} \mid a \in \C^K\bigr\},
  \qquad
  \mathfrak{z}_{\boldsymbol{\tau}}^{\mathrm{reg}}
  = \bigl\{\Lambda_{\boldsymbol{\tau}}^{\mathrm{ss}}(a) \mid a \in \Conf_K(\C)\bigr\},
\end{equation}
and let $\mathcal{O}_{\boldsymbol{\tau}} \subset \mathfrak{l}_{\boldsymbol{\tau}}$ be the
nilpotent $L_{\boldsymbol{\tau}}^{\mathrm{par}}$-orbit of
$N_{\boldsymbol{\tau}} = (\oplus_r N_{\lambda^{(i,r)}})_{i\in I}$. Set
$\Lambda_{\boldsymbol{\tau}}(a) = \Lambda_{\boldsymbol{\tau}}^{\mathrm{ss}}(a) + N_{\boldsymbol{\tau}}$.
Because each column $r$ has at least one nonzero block $V_{i,r}$, we have
$\dim \mathfrak{z}_{\boldsymbol{\tau}} = K$ and
\begin{equation}\label{eq:stratum-orbit}
  \mathfrak{g}_{\mathbf{v},\boldsymbol{\tau}}
  = \Ad(G_{\mathbf{v}})\bigl(\mathfrak{z}_{\boldsymbol{\tau}}^{\mathrm{reg}} + \mathcal{O}_{\boldsymbol{\tau}}\bigr).
\end{equation}

\begin{lemma}\label{lem:closure}
For every refined Jordan datum $\boldsymbol{\tau}$, the Zariski closure of
$\mathfrak{g}_{\mathbf{v},\boldsymbol{\tau}}$ in $\mathfrak{g}_{\mathbf{v}}$ is
\begin{equation}\label{eq:stratum-closure}
  \ov{\mathfrak{g}}_{\mathbf{v},\boldsymbol{\tau}}
  = \Ad(G_{\mathbf{v}})\bigl(\mathfrak{z}_{\boldsymbol{\tau}} + \ov{\mathcal{O}}_{\boldsymbol{\tau}}
                            + \mathfrak{n}_{\boldsymbol{\tau}}\bigr).
\end{equation}
\end{lemma}

\begin{proof}
Set $F = \mathfrak{z}_{\boldsymbol{\tau}} + \ov{\mathcal{O}}_{\boldsymbol{\tau}} + \mathfrak{n}_{\boldsymbol{\tau}}$.
Normalized block traces split $\mathfrak{l}_{\boldsymbol{\tau}}$ into its block-scalar and
block-traceless parts, placing $\mathfrak{z}_{\boldsymbol{\tau}}$ in the former and the
nilpotent closure $\ov{\mathcal{O}}_{\boldsymbol{\tau}}$ in the latter. Hence $F$ is closed and
irreducible, and it is $P_{\boldsymbol{\tau}}$-stable because it is the preimage of an
$L_{\boldsymbol{\tau}}^{\mathrm{par}}$-stable subset of $\mathfrak{l}_{\boldsymbol{\tau}}$.
The flag projection
\[
  G_{\mathbf{v}} \times^{P_{\boldsymbol{\tau}}} F
  \hookrightarrow (G_{\mathbf{v}}/P_{\boldsymbol{\tau}}) \times \mathfrak{g}_{\mathbf{v}}
  \longrightarrow \mathfrak{g}_{\mathbf{v}}
\]
is proper, so its image is closed, irreducible, and contains
$\mathfrak{g}_{\mathbf{v},\boldsymbol{\tau}}$. For $z \in \mathfrak{z}_{\boldsymbol{\tau}}^{\mathrm{reg}}$,
the centralizer of $z + N_{\boldsymbol{\tau}}$ in $G_{\mathbf{v}}$ is
$C_{L_{\boldsymbol{\tau}}^{\mathrm{par}}}(N_{\boldsymbol{\tau}})$, and only permutations of
identical eigenvalue columns yield conjugate $z + N_{\boldsymbol{\tau}}$. The map
$(g,z) \mapsto \Ad(g)(z + N_{\boldsymbol{\tau}})$ therefore gives
\[
  \dim \mathfrak{g}_{\mathbf{v},\boldsymbol{\tau}}
  = K + \dim G_{\mathbf{v}} - \dim \mathfrak{l}_{\boldsymbol{\tau}} + \dim \mathcal{O}_{\boldsymbol{\tau}}
  = \dim\bigl(G_{\mathbf{v}} \times^{P_{\boldsymbol{\tau}}} F\bigr).
\]
Since the image of the flag projection is irreducible of dimension at most
$\dim \mathfrak{g}_{\mathbf{v},\boldsymbol{\tau}}$, it equals
$\ov{\mathfrak{g}}_{\mathbf{v},\boldsymbol{\tau}}$.
\end{proof}

\begin{proposition}\label{prop:frontier}
The decomposition $\mathfrak{g}_{\mathbf{v}} = \bigsqcup_{\boldsymbol{\tau}} \mathfrak{g}_{\mathbf{v},\boldsymbol{\tau}}$
satisfies the frontier condition: for any refined Jordan data $\boldsymbol{\tau}', \boldsymbol{\tau}$,
either $\mathfrak{g}_{\mathbf{v},\boldsymbol{\tau}'} \subset \ov{\mathfrak{g}}_{\mathbf{v},\boldsymbol{\tau}}$
or $\mathfrak{g}_{\mathbf{v},\boldsymbol{\tau}'} \cap \ov{\mathfrak{g}}_{\mathbf{v},\boldsymbol{\tau}} = \varnothing$.
Accordingly, $\boldsymbol{\tau}' \le \boldsymbol{\tau}$ if
$\mathfrak{g}_{\mathbf{v},\boldsymbol{\tau}'} \subset \ov{\mathfrak{g}}_{\mathbf{v},\boldsymbol{\tau}}$
defines a partial order with
$\ov{\mathfrak{g}}_{\mathbf{v},\boldsymbol{\tau}} = \bigsqcup_{\boldsymbol{\tau}' \le \boldsymbol{\tau}} \mathfrak{g}_{\mathbf{v},\boldsymbol{\tau}'}$.
Each stratum $\mathfrak{g}_{\mathbf{v},\boldsymbol{\tau}}$ is locally closed in
$\mathfrak{g}_{\mathbf{v}}$, and for every $d \ge 0$ the union
\begin{equation}\label{eq:dim-filtration}
  \mathfrak{g}_{\mathbf{v},\le d}
  := \bigsqcup_{\dim \mathfrak{g}_{\mathbf{v},\boldsymbol{\tau}} \le d}
     \mathfrak{g}_{\mathbf{v},\boldsymbol{\tau}}
\end{equation}
is closed, $G_{\mathbf{v}}$-invariant, and $T$-invariant.
\end{proposition}

\begin{proof}
Fix refined Jordan data $\boldsymbol{\tau} = (\lambda^{(i,r)})_{i,r}$ and
$\boldsymbol{\tau}' = (\nu^{(i,s)})_{i,s}$ with $K$ and $K'$ columns. Since
$\ov{\mathfrak{g}}_{\mathbf{v},\boldsymbol{\tau}}$ is $G_{\mathbf{v}}$-invariant and every
element of $\mathfrak{g}_{\mathbf{v},\boldsymbol{\tau}'}$ is conjugate to
$\Lambda_{\boldsymbol{\tau}'}(b)$ for some $b \in \Conf_{K'}(\C)$, it suffices to show that
\[
  S := \bigl\{b \in \Conf_{K'}(\C) \mid \Lambda_{\boldsymbol{\tau}'}(b)
              \in \ov{\mathfrak{g}}_{\mathbf{v},\boldsymbol{\tau}}\bigr\}
\]
is either empty or all of $\Conf_{K'}(\C)$.

By Lemma~\ref{lem:closure}, $\Lambda_{\boldsymbol{\tau}'}(b) \in \ov{\mathfrak{g}}_{\mathbf{v},\boldsymbol{\tau}}$
if and only if it is conjugate to $z + n + u$ with
$z = \Lambda_{\boldsymbol{\tau}}^{\mathrm{ss}}(a) \in \mathfrak{z}_{\boldsymbol{\tau}}$,
$n \in \ov{\mathcal{O}}_{\boldsymbol{\tau}}$, and $u \in \mathfrak{n}_{\boldsymbol{\tau}}$.
Conjugating by the unipotent radical of $P_{\boldsymbol{\tau}}$, we eliminate all off-diagonal
blocks of $u$ linking distinct eigenvalues in order of increasing distance from the block
diagonal: at each step the linear operator on the $(r,r')$-block is
$(a_{r'} - a_r)\Id$ plus a nilpotent operator, hence invertible. After this conjugation, the
remaining upper-triangular part $u$ commutes with $z$. Because $n + u$ is block upper-triangular
with nilpotent diagonal blocks, it is nilpotent. Thus $z$ and $n + u$ are the semisimple and
nilpotent parts of $z + n + u$.

Now $z$ is conjugate to $\Lambda_{\boldsymbol{\tau}'}^{\mathrm{ss}}(b)$ if and only if there is
a surjection $c\colon \{1,\dots,K\} \twoheadrightarrow \{1,\dots,K'\}$ satisfying
\[
  \sum_{r \in c^{-1}(s)} |\lambda^{(i,r)}| = |\nu^{(i,s)}|
  \qquad (i \in I,\; 1 \le s \le K'),
\]
with $a_r = b_{c(r)}$. Given $c$, the restriction of $n + u$ to each grouped eigenspace
$\bigoplus_{r\in c^{-1}(s)} V_{i,r}$ must have Jordan type $\nu^{(i,s)}$. Because the
admissible diagonal blocks of $n$ and strictly upper-triangular blocks of $u$ on these subspaces
depend only on $c$ and the partitions---not on the distinct values $b_s$---the same matrices $n,u$
work for every $b \in \Conf_{K'}(\C)$. Thus $S$ is empty or all of $\Conf_{K'}(\C)$, proving the
frontier condition.

By~\eqref{eq:stratum-orbit} and Chevalley's theorem, each stratum is constructible and dense in
its irreducible closure, so it contains a dense open subset of its closure. Two distinct strata
cannot have the same closure without their dense open subsets meeting. Hence
$\boldsymbol{\tau}' \le \boldsymbol{\tau}$ with $\boldsymbol{\tau}' \neq \boldsymbol{\tau}$
forces strict containment of closures and a strict drop in dimension, proving antisymmetry.
Removing the finitely many strictly smaller closures exhibits each stratum as locally closed,
and $\mathfrak{g}_{\mathbf{v},\le d} = \bigcup_{\dim \mathfrak{g}_{\mathbf{v},\boldsymbol{\tau}} \le d} \ov{\mathfrak{g}}_{\mathbf{v},\boldsymbol{\tau}}$
is closed because there are only finitely many refined Jordan data for $\mathbf{v}$. Finally,
every stratum is preserved by $G_{\mathbf{v}}$-conjugation and by simultaneous scaling via
$\C_q^*$ (with all $\C_{t_e}^*$ acting trivially), so $\mathfrak{g}_{\mathbf{v},\le d}$ is both
$G_{\mathbf{v}}$-invariant and $T$-invariant.
\end{proof}

From now on we endow each $\mathfrak{g}_{\mathbf{v},\boldsymbol{\tau}}$ and
$\mathfrak{g}_{\mathbf{v},\le d}$ with its reduced subscheme structure, and denote by
$\mathcal{Z}_{\mathbf{v},\boldsymbol{\tau}}^{Q^l} := \pi^{-1}([\mathfrak{g}_{\mathbf{v},\boldsymbol{\tau}}/G_{\mathbf{v}}])$
and $\mathcal{Z}_{\mathbf{v},\le d}^{Q^l} := \pi^{-1}([\mathfrak{g}_{\mathbf{v},\le d}/G_{\mathbf{v}}])$
their scheme-theoretic preimages inside $\mathcal{Z}_{\mathbf{v}}^{Q^l}$.

\subsection{Vector-bundle structure on the incidence strata}

\begin{lemma}\label{lem:hom-cz}
Let $M$ and $N$ be finite-dimensional $\C[z]$-modules whose Jordan block sizes at each $c \in \C$
are given by partitions $\lambda(c)$ and $\nu(c)$. Then
\[
  \dim \Hom_{\C[z]}(M, N)
  = \sum_{c\in\C} \sum_{a,b \ge 1} \min\{\lambda_a(c), \nu_b(c)\},
\]
with missing parts of a partition understood to be zero.
\end{lemma}

\begin{proof}
Homomorphisms between generalized eigenspaces for distinct eigenvalues vanish, reducing the
claim to indecomposable modules at the same eigenvalue $c$. A $\C[z]$-linear map
$\C[z]/(z-c)^a \to \C[z]/(z-c)^b$ is determined by the image of $1$, which may be any element
annihilated by $(z-c)^a$. The subspace of such elements has dimension $\min(a,b)$.
\end{proof}

\begin{lemma}\label{lem:incidence-bundle}
For every refined Jordan datum $\boldsymbol{\tau}$, the projection of classical stacks
$\mathcal{Z}_{\mathbf{v},\boldsymbol{\tau}}^{Q^l} \to [\mathfrak{g}_{\mathbf{v},\boldsymbol{\tau}}/G_{\mathbf{v}}]$
is a $T$-equivariant vector bundle of rank
\[
  \sum_{e\in E} \sum_{r=1}^K \sum_{a,b \ge 1}
  \min\bigl\{\lambda_a^{(s(e),r)},\, \lambda_b^{(t(e),r)}\bigr\}.
\]
\end{lemma}

\begin{proof}
Consider the trivial vector bundle $\mathcal{E} = \mathfrak{g}_{\mathbf{v}} \times \Rep_Q(\mathbf{v})$
over $\mathfrak{g}_{\mathbf{v}}$ and the $(T \times G_{\mathbf{v}})$-equivariant bundle map
\[
  \phi\colon \mathcal{E} \longrightarrow \mathcal{E} \otimes q,
  \qquad
  (\omega, X) \longmapsto \bigl(\omega,\, (\omega_{t(e)} X_e - X_e \omega_{s(e)})_{e\in E}\bigr),
\]
where the twist by $q$ accounts for $\omega \mapsto q\omega$. By definition,
$Z_{\mathbf{v}}^{Q^l}$ is the scheme-theoretic inverse image of the zero section of
$\mathcal{E} \otimes q$ under $\phi$. Over $\omega \in \mathfrak{g}_{\mathbf{v}}$, the kernel
of $\phi$ is $\bigoplus_{e\in E} \Hom_{\C[z]}(V_{s(e)}^\omega, V_{t(e)}^\omega)$, where $z$ acts
by $\omega_i$ on $V_i^\omega$. By Lemma~\ref{lem:hom-cz}, $\phi$ has constant rank over the
reduced locally closed stratum $\mathfrak{g}_{\mathbf{v},\boldsymbol{\tau}}$. A constant-rank
morphism of vector bundles over a reduced base has a locally free kernel whose total space
coincides scheme-theoretically with its zero locus, so
$Z_{\mathbf{v},\boldsymbol{\tau}}^{Q^l} \to \mathfrak{g}_{\mathbf{v},\boldsymbol{\tau}}$ is a
$(T \times G_{\mathbf{v}})$-equivariant vector bundle of the stated rank. Passing to quotients
by $G_{\mathbf{v}}$ gives the claim.
\end{proof}

\subsection{The universal spectrum K\"unneth property for the strata}

To identify each base stratum $[\mathfrak{g}_{\mathbf{v},\boldsymbol{\tau}}/(T \times G_{\mathbf{v}})]$
with a configuration-space quotient, we first record the finite \'etale root-ordering cover for
monic polynomials with prescribed root multiplicities.

\begin{lemma}\label{lem:root-ordering}
Fix positive integers $\mathbf{M} = (M_1,\dots,M_K)$ with sum $N \ge 1$, and let $Y_{\mathbf{M}}$
be the reduced image of $\Conf_K(\C)$ under the polynomial map
\[
  \psi\colon \Conf_K(\C) \longrightarrow \Aff^N,
  \qquad
  \psi(a) = \prod_{r=1}^K (t - a_r)^{M_r}.
\]
Let $H_{\mathbf{M}} = \{\sigma \in S_K \mid M_{\sigma(r)} = M_r\}$. Then $\psi\colon \Conf_K(\C) \to Y_{\mathbf{M}}$
is a finite \'etale cover, and the map
\[
  H_{\mathbf{M}} \times \Conf_K(\C)
  \longrightarrow \Conf_K(\C) \times_{Y_{\mathbf{M}}} \Conf_K(\C),
  \qquad
  (\sigma, a) \longmapsto (a, \sigma a),
\]
is an isomorphism (where $(\sigma a)_m := a_{\sigma^{-1}(m)}$).
\end{lemma}

\begin{proof}
The extension $\ov{\psi}\colon \Aff^K \to \Aff^N$ is finite onto its closed image by
integrality of the roots (each $a_r$ satisfies $\ov{\psi}(a)(a_r) = 0$ since $M_r \ge 1$). A
point of $\Aff^K$ lies in the collision locus $D = \Aff^K \setminus \Conf_K(\C)$ if and only if
its image polynomial has strictly fewer than $K$ distinct roots. Thus
$\Conf_K(\C) = \ov{\psi}^{-1}(\ov{\psi}(\Aff^K) \setminus \ov{\psi}(D))$ is the full preimage
of $Y_{\mathbf{M}}$, and $\psi\colon \Conf_K(\C) \to Y_{\mathbf{M}}$ is finite.

The partial derivatives $\partial_{a_r}\psi = -M_r \psi/(t - a_r)$ are linearly independent at
distinct roots (divide a linear relation by $\psi$ and take residues at $t = a_r$), so $\psi$ is
unramified. Its geometric fibres are therefore reduced and have constant cardinality
$|H_{\mathbf{M}}|$. Since $Y_{\mathbf{M}}$ is reduced, $\psi_* \mathcal{O}$ is locally free
(Stacks Project, Tag~0FWH), making $\psi$ finite \'etale. The displayed map is a fibrewise
bijection between finite \'etale covers of $\Conf_K(\C)$, hence an isomorphism.
\end{proof}

\begin{proposition}\label{prop:stratum-conf}
For every refined Jordan datum $\boldsymbol{\tau}$, there is an isomorphism of quotient stacks
over $BT$,
\begin{equation}\label{eq:stratum-conf}
  \bigl[\mathfrak{g}_{\mathbf{v},\boldsymbol{\tau}}/(T \times G_{\mathbf{v}})\bigr]
  \cong \bigl[\Conf_K(\C)/\wh{S}_{\boldsymbol{\tau}}\bigr],
\end{equation}
where $\wh{S}_{\boldsymbol{\tau}} = \wt{S}_{\boldsymbol{\tau}} \rtimes T$ for the group and
action constructed in the proof below.
\end{proposition}

\begin{proof}
When $\mathbf{v} = \mathbf{0}$, we have $K = 0$, $\Conf_0(\C) = \pt$, and
$\wh{S}_{\boldsymbol{\tau}} = T$, making~\eqref{eq:stratum-conf} immediate. Assume
$\mathbf{v} \neq \mathbf{0}$ and write $m_{i,r,\ell}$ for the multiplicity of the part $\ell$
in $\lambda^{(i,r)}$. Using the matching Jordan bases chosen for identical columns
$(\lambda^{(i,r)})_{i\in I}$, set
\[
  S_{\boldsymbol{\tau}}
  = \prod_{i,r} \Aut_{\C[z]}\!\left(\bigoplus_{\ell} (\C[z]/z^\ell)^{m_{i,r,\ell}}\right)
  = \Stab_{G_{\mathbf{v}}}(\Lambda_{\boldsymbol{\tau}}(a))
  \qquad \bigl(a \in \Conf_K(\C)\bigr).
\]
Let $\Gamma_{\boldsymbol{\tau}} \subset S_K$ be the subgroup of permutations preserving the
columns $(\lambda^{(i,r)})_{i\in I}$, embedded in $G_{\mathbf{v}}$ via the matching
block-permutation matrices $w_\sigma$ (sending the chosen basis of $V_{i,r}$ to that of
$V_{i,\sigma(r)}$), and put $\wt{S}_{\boldsymbol{\tau}} = S_{\boldsymbol{\tau}} \rtimes \Gamma_{\boldsymbol{\tau}}$.
Let $d_{\boldsymbol{\tau}}(q) \in G_{\mathbf{v}}$ be the direct sum, over all vertices $i$,
columns $r$, and parts $\ell \in \lambda^{(i,r)}$, of the diagonal matrices
$\mathrm{diag}(q^{\ell-1}, q^{\ell-2}, \dots, 1)$ on the corresponding superdiagonal Jordan
blocks. Direct calculation on each Jordan block gives
\[
  \Lambda_{\boldsymbol{\tau}}(\sigma a) = w_\sigma \Lambda_{\boldsymbol{\tau}}(a) w_\sigma^{-1}
  \quad (\sigma \in \Gamma_{\boldsymbol{\tau}}),
  \qquad
  d_{\boldsymbol{\tau}}(q)\Lambda_{\boldsymbol{\tau}}(qa)d_{\boldsymbol{\tau}}(q)^{-1}
  = q\Lambda_{\boldsymbol{\tau}}(a).
\]
Define a $T$-action on $\wt{S}_{\boldsymbol{\tau}}$ by letting $\C_q^*$ act via
$q \cdot h = d_{\boldsymbol{\tau}}(q)^{-1} h d_{\boldsymbol{\tau}}(q)$ and all arrow factors
$\C_{t_e}^*$ act trivially, and set $\wh{S}_{\boldsymbol{\tau}} = \wt{S}_{\boldsymbol{\tau}} \rtimes T$.
Its structure map to $T$ is the projection, and $\wh{S}_{\boldsymbol{\tau}}$ acts on
$\Conf_K(\C)$ via $\wt{S}_{\boldsymbol{\tau}} \twoheadrightarrow \Gamma_{\boldsymbol{\tau}}$
together with scalar multiplication by $q$.

Consider the global morphism
\[
  \Phi\colon \Conf_K(\C) \times G_{\mathbf{v}} \longrightarrow \mathfrak{g}_{\mathbf{v},\boldsymbol{\tau}},
  \qquad
  (a,g) \longmapsto g^{-1}\Lambda_{\boldsymbol{\tau}}(a)g,
\]
where $\wt{S}_{\boldsymbol{\tau}}$ acts freely on the left by
$u \cdot (a,g) = (\bar{u}\cdot a, ug)$ via
$\wt{S}_{\boldsymbol{\tau}} \twoheadrightarrow \Gamma_{\boldsymbol{\tau}}$. This map is
$\wt{S}_{\boldsymbol{\tau}}$-invariant, equivariant for $G_{\mathbf{v}}$ (acting by right
multiplication on the second factor and inverse conjugation on
$\mathfrak{g}_{\mathbf{v},\boldsymbol{\tau}}$), and equivariant for $T$ (with $\C_q^*$ acting
by $q \cdot (a,g) = (qa, d_{\boldsymbol{\tau}}(q)^{-1}g)$ and $\C_{t_e}^*$ acting trivially). We
claim that $\Phi$ is an \'etale-locally trivial $\wt{S}_{\boldsymbol{\tau}}$-torsor.

\emph{Local frames.} Put $M_r = \sum_{i\in I} |\lambda^{(i,r)}| \ge 1$. Because
$\mathfrak{g}_{\mathbf{v},\boldsymbol{\tau}}$ is reduced, the characteristic polynomial of
$\bigoplus_{i\in I}\omega_i$ defines a scheme-theoretic morphism
$\mathfrak{g}_{\mathbf{v},\boldsymbol{\tau}} \to Y_{\mathbf{M}}$. Pull back the finite \'etale
cover of Lemma~\ref{lem:root-ordering} along this morphism to obtain a reduced finite \'etale
cover of $\mathfrak{g}_{\mathbf{v},\boldsymbol{\tau}}$. On this cover, the Chinese remainder
idempotents split each trivial vertex bundle into generalized eigenspace bundles
$V_{i,r} = \ker((\omega_i - a_r \Id)^{M_r})$. For each vertex $i$ and each integer $m \ge 0$,
the ranks of $(\omega_i - a_r\Id)^m|_{V_{i,r}}$ are lower semicontinuous with constant sum over
$r$, hence locally constant. The prescribed column types therefore cut out an open-and-closed
subcover meeting every geometric fibre. Over this reduced subcover, all kernels of powers of
$(\omega_i - a_r\Id)|_{V_{i,r}}$ are vector subbundles. Lifting the cyclic generators of a
Jordan basis at a point to local sections of the corresponding kernel subbundles produces chains
whose determinant is invertible on a Zariski neighborhood, giving \'etale-local sections of
$\Phi$.

\emph{Functorial torsor structure.} Let $R$ be any $\C$-algebra and let $(a^0,g_0), (a,g)$ be
$R$-points of $\Conf_K(\C) \times G_{\mathbf{v}}$ with $\Phi(a^0, g_0) = \Phi(a, g)$. Their
direct-sum characteristic polynomials agree in $Y_{\mathbf{M}}(R)$, so Lemma~\ref{lem:root-ordering}
produces a unique locally constant $\sigma \in H_{\mathbf{M}}$ on $\Spec R$ with
$a = \sigma a^0$ on each piece of a finite open-and-closed decomposition. Fix a nonempty piece
where $\sigma$ is constant. Evaluating at the residue field of a maximal ideal compares
generalized eigenspaces and Jordan types at every vertex $i$---including when summands
vanish---forcing $\sigma \in \Gamma_{\boldsymbol{\tau}}$. Then
$\Lambda_{\boldsymbol{\tau}}(a) = w_\sigma \Lambda_{\boldsymbol{\tau}}(a^0) w_\sigma^{-1}$, so
$s' := w_\sigma^{-1} g g_0^{-1} \in G_{\mathbf{v}}(R)$ commutes with
$\Lambda_{\boldsymbol{\tau}}(a^0)$. For $r \neq r'$, the $(r,r')$-block equation is
$(a_r^0 - a_{r'}^0) s'_{r,r'} + N_{\lambda^{(i,r)}} s'_{r,r'} - s'_{r,r'} N_{\lambda^{(i,r')}} = 0$.
Since $a_r^0 - a_{r'}^0 \in R^\times$ and the commutator with nilpotent blocks is nilpotent, the
operator is invertible over $R$ and kills $s'_{r,r'}$. On the diagonal blocks, commutation with
$N_{\lambda^{(i,r)}}$ places $s' \in S_{\boldsymbol{\tau}}(R)$. By normality of
$S_{\boldsymbol{\tau}}$, the element $u := w_\sigma s' = g g_0^{-1} \in \wt{S}_{\boldsymbol{\tau}}(R)$
is the unique element taking $(a^0,g_0)$ to $(a,g)$ over $R$.

Thus $\Phi$ is an \'etale-locally trivial $\wt{S}_{\boldsymbol{\tau}}$-torsor. On frames,
scaling by $q \in \C_q^*$ conjugates left multiplication by $h \in \wt{S}_{\boldsymbol{\tau}}$
to left multiplication by $d_{\boldsymbol{\tau}}(q)^{-1} h d_{\boldsymbol{\tau}}(q)$, and both
commute with right multiplication by $G_{\mathbf{v}}$. Taking the quotient by
$T \times G_{\mathbf{v}}$ yields~\eqref{eq:stratum-conf} over $BT$.
\end{proof}

\begin{lemma}\label{lem:levi-decomp}
The algebraic group $S_{\boldsymbol{\tau}}$ admits a Levi decomposition
\[
  S_{\boldsymbol{\tau}} = U_{\boldsymbol{\tau}} \rtimes L_{\boldsymbol{\tau}},
  \qquad
  L_{\boldsymbol{\tau}} = \prod_{i,r,\ell} \GL_{m_{i,r,\ell}},
\]
with $U_{\boldsymbol{\tau}}$ connected and unipotent. Its extensions therefore decompose as
\[
  \wt{S}_{\boldsymbol{\tau}} = U_{\boldsymbol{\tau}} \rtimes H_{\boldsymbol{\tau}},
  \quad H_{\boldsymbol{\tau}} = L_{\boldsymbol{\tau}} \rtimes \Gamma_{\boldsymbol{\tau}},
  \qquad
  \wh{S}_{\boldsymbol{\tau}} = U_{\boldsymbol{\tau}} \rtimes \wh{H}_{\boldsymbol{\tau}},
  \quad \wh{H}_{\boldsymbol{\tau}} = T \times H_{\boldsymbol{\tau}}.
\]
\end{lemma}

\begin{proof}
Fix a single pair $(i,r)$ and write
$M = \bigoplus_\ell (\C[z]/z^\ell)^{m_\ell}$ and $G = \Aut_{\C[z]}(M)$. Represent each
$f \in \End_{\C[z]}(M)$ as a block matrix $(f_{ab})$ with
$f_{ab} \in \Hom_{\C[z]}((\C[z]/z^b)^{m_b}, (\C[z]/z^a)^{m_a})$. Whenever $a > b$, every
$\C[z]$-linear map $\C[z]/z^b \to \C[z]/z^a$ lands in $z^{a-b}(\C[z]/z^a) \subset z(\C[z]/z^a)$.
Hence for $b \neq \ell$, every off-diagonal composite $f_{\ell b} g_{b\ell}$ maps into
$z(\C[z]/z^\ell)^{m_\ell}$---directly when $b < \ell$, and by $\C[z]$-linearity of $f_{\ell b}$
when $b > \ell$---so its constant term vanishes. Evaluating the constant term of each diagonal
block thus defines a surjective $\C$-algebra homomorphism
\[
  \wt{\varphi}\colon \End_{\C[z]}(M) \longrightarrow \prod_\ell \Mat_{m_\ell}(\C),
  \qquad
  f \longmapsto \bigl(f_{\ell\ell}(0)\bigr)_\ell.
\]
To prove that $J := \ker(\wt{\varphi})$ is nilpotent, assign weight $2k - \ell$ to each basis
vector $z^k e_{\ell,j}$ ($0 \le k < \ell$, $1 \le j \le m_\ell$) of $M$. Any $f \in J$ maps
$z^k e_{\ell,j}$ into a linear combination of basis vectors of strictly larger weight: on the
same block $a = \ell$, $k$ increases by at least $1$. For $a < \ell$, $-\ell$ increases by
$\ell - a \ge 1$, and for $a > \ell$, multiplication by $z^{a-\ell}$ increases $2k - \ell$ by at
least $2(a-\ell) - (a-\ell) = a - \ell \ge 1$. Since $M$ is finite-dimensional, $J$ is
nilpotent. Because $\End_{\C[z]}(M)/J \cong \prod_\ell \Mat_{m_\ell}(\C)$ is semisimple, $J$ is
the Jacobson radical of $\End_{\C[z]}(M)$.

Restricting $\wt{\varphi}$ to units yields a surjection $\varphi\colon G \to \prod_\ell \GL_{m_\ell}(\C)$
with connected unipotent kernel $U = 1 + J$, split by the section
$(g_\ell)_\ell \mapsto \bigoplus_\ell (\Id_{\C[z]/z^\ell} \otimes g_\ell)$. Taking the product
over all $(i,r)$ gives $S_{\boldsymbol{\tau}} = U_{\boldsymbol{\tau}} \rtimes L_{\boldsymbol{\tau}}$.
As the unipotent radical of $S_{\boldsymbol{\tau}}$, $U_{\boldsymbol{\tau}}$ is characteristic
in $S_{\boldsymbol{\tau}}$ and hence normalized by $\Gamma_{\boldsymbol{\tau}}$ and $T$. The
matching column bases ensure that $L_{\boldsymbol{\tau}}$ is $\Gamma_{\boldsymbol{\tau}}$-stable.
On each summand $(\C[z]/z^\ell) \otimes \C^{m_{i,r,\ell}}$, the scaling matrix
$d_{\boldsymbol{\tau}}(q)$ acts as $\mathrm{diag}(q^{\ell-1},\dots,1) \otimes \Id_{\C^{m_{i,r,\ell}}}$,
which commutes with both $L_{\boldsymbol{\tau}}$ and $\Gamma_{\boldsymbol{\tau}}$. Thus $T$
acts trivially on $H_{\boldsymbol{\tau}}$, giving $\wh{H}_{\boldsymbol{\tau}} = T \times H_{\boldsymbol{\tau}}$.
\end{proof}

\begin{lemma}\label{lem:unipotent-inflation}
Let $1 \to U \to \wh{H} \to H \to 1$ be an exact sequence of complex linear algebraic groups
with $U$ unipotent. Suppose $\wh{H}$ acts on a finite-type complex scheme $B$ with $U$ acting
trivially on $B$, and let $\wh{H} \to T$ factor through $H$. Then inflation induces an
equivalence of $A_T$-modules
\[
  K\bigl(\Coh_H(B)\bigr) \xrightarrow{\;\sim\;} K\bigl(\Coh_{\wh{H}}(B)\bigr).
\]
\end{lemma}

\begin{proof}
Identify $\Coh_H(B)$ with the full subcategory of $\Coh_{\wh{H}}(B)$ on which $U$ acts
trivially. It is closed under subobjects, quotients, and finite direct sums. For
$\mathcal{F} \in \Coh_{\wh{H}}(B)$ and a basis $x_1,\dots,x_d$ of $\mathrm{Lie}\,U$,
\[
  \mathcal{F}^U = \ker\Bigl(\mathcal{F} \xrightarrow{(D_{x_1},\dots,D_{x_d})} \mathcal{F}^{\oplus d}\Bigr),
\]
because $U$ is connected in characteristic zero and acts trivially on $B$. The operators
$D_{x_r}$ are $\mathcal{O}_B$-linear, so $\mathcal{F}^U$ is coherent, and normality of $U$ makes
it $\wh{H}$-equivariant. Every affine open of $B$ is $U$-invariant. If $\mathcal{F} \neq 0$, its
sections on some affine open contain a nonzero finite-dimensional $U$-subrepresentation and
hence a nonzero $U$-invariant. Starting with $\mathcal{F}_0 = 0$, the filtration
$\mathcal{F}_{j+1}/\mathcal{F}_j = (\mathcal{F}/\mathcal{F}_j)^U$ has quotients in $\Coh_H(B)$
and reaches $\mathcal{F}$ in finitely many steps by Noetherianity. Quillen d\'evissage
\cite{Qui73} gives the equivalence, which is $A_T$-linear because inflation commutes with
tensoring by $T$-representations.
\end{proof}

\begin{lemma}\label{lem:BH-kunneth}
Let $H$ be a complex reductive algebraic group, possibly disconnected. Then the $T$-stack $BH$
with trivial $T$-action satisfies the universal spectrum K\"unneth property.
\end{lemma}

\begin{proof}
Over $\C$, any finite-component extension of a connected reductive group is linearly reductive.
Let $\Irr(H)$ be the set of isomorphism classes of irreducible finite-dimensional rational
$H$-representations. Because $H$ acts trivially on any test scheme $W$ with commuting actions of
$T$ and $G'$, isotypic decomposition yields an equivalence of abelian categories
\[
  \Coh_{T \times H \times G'}(W)
  \simeq \bigoplus_{\eta \in \Irr(H)} \Coh_{T \times G'}(W),
\]
where every coherent sheaf has finite isotypic support: on each open in a finite affine open
cover of $W$, finitely many module generators span finite-dimensional $H$-subrepresentations,
and multiplying by regular functions introduces no new isotypic types since $H$ acts trivially
on $W$. Because connective $K$-theory commutes with filtered unions of finite direct sums,
\[
  \mathbf{K}_T(BH) \simeq \bigoplus_{\eta \in \Irr(H)} A_T,
  \qquad
  \mathbf{K}_T(BH \times \mathcal{W}) \simeq \bigoplus_{\eta \in \Irr(H)} \mathbf{K}_T(\mathcal{W}),
\]
under which the external-product map is the evident equivalence.
\end{proof}

\begin{proposition}\label{prop:strata-kunneth}
For every refined Jordan datum $\boldsymbol{\tau}$, both $[\Conf_K(\C)/\wh{S}_{\boldsymbol{\tau}}] \to BT$
and the incidence stratum $\mathcal{Z}_{\mathbf{v},\boldsymbol{\tau}}^{Q^l}$ satisfy the
universal spectrum K\"unneth property.
\end{proposition}

\begin{proof}
\emph{Step 1: Reduction to $H_{\boldsymbol{\tau}}$.} By Lemma~\ref{lem:levi-decomp},
$\wh{S}_{\boldsymbol{\tau}} = U_{\boldsymbol{\tau}} \rtimes (T \times H_{\boldsymbol{\tau}})$.
Applying Lemma~\ref{lem:unipotent-inflation} to
$1 \to U_{\boldsymbol{\tau}} \to \wh{S}_{\boldsymbol{\tau}} \to T \times H_{\boldsymbol{\tau}} \to 1$
acting on $\Conf_K(\C)$ (where $U_{\boldsymbol{\tau}}$ acts trivially) yields an equivalence of
$A_T$-modules
\[
  \mathbf{K}_T\bigl([\Conf_K(\C)/H_{\boldsymbol{\tau}}]\bigr)
  \xrightarrow{\;\sim\;}
  K\bigl(\Coh_{\wh{S}_{\boldsymbol{\tau}}}(\Conf_K(\C))\bigr).
\]
For any test stack $\mathcal{W} = [W/G']$, the fibre product
$[\Conf_K(\C)/\wh{S}_{\boldsymbol{\tau}}] \times_{BT} [\mathcal{W}/T]$ is
$[(\Conf_K(\C) \times W)/(\wh{S}_{\boldsymbol{\tau}} \times G')]$, on which
$U_{\boldsymbol{\tau}} \subset \ker(\wh{S}_{\boldsymbol{\tau}} \to T)$ acts trivially.
Applying Lemma~\ref{lem:unipotent-inflation} to
$1 \to U_{\boldsymbol{\tau}} \to \wh{S}_{\boldsymbol{\tau}} \times G' \to T \times H_{\boldsymbol{\tau}} \times G' \to 1$
gives
\[
  \mathbf{K}_T\bigl([\Conf_K(\C)/H_{\boldsymbol{\tau}}] \times \mathcal{W}\bigr)
  \xrightarrow{\;\sim\;}
  K\bigl(\Coh_{\wh{S}_{\boldsymbol{\tau}} \times G'}(\Conf_K(\C) \times W)\bigr).
\]
Since inflation commutes with external products, this reduces the claim for
$[\Conf_K(\C)/\wh{S}_{\boldsymbol{\tau}}]$ to the $T$-stack $[\Conf_K(\C)/H_{\boldsymbol{\tau}}]$.

\emph{Step 2: Induction along collision strata.} We prove by induction on $k \ge 0$ that
$[\Conf_k(\C)/H]$ satisfies the universal spectrum K\"unneth property for every complex
reductive group $H$ (possibly disconnected) equipped with a homomorphism $H \to S_k$, where $H$
permutes coordinates and $T$ scales them via $q$.

The base case $k = 0$ is Lemma~\ref{lem:BH-kunneth}. For every $k \ge 0$, $[\Aff^k/H] \to BH$
is a $T$-equivariant vector bundle over $BH$, so it satisfies the property by
Lemmas~\ref{lem:BH-kunneth} and~\ref{lem:permanence}(3). Now assume $k \ge 1$, and for
$0 \le r \le k - 1$ let $D_{\le r} \subset \Aff^k$ be the reduced closed subscheme where the $k$
coordinates take at most $r$ distinct values. This gives a $(T \times H)$-invariant closed
filtration of the collision complement:
\[
  \varnothing = D_{\le 0} \subset D_{\le 1} \subset \dots \subset D_{\le k-1}
  = \Aff^k \setminus \Conf_k(\C).
\]
For any partition $\mathcal{P}$ of $\{1,\dots,k\}$ into $r$ blocks, let
$D_{\mathcal{P}}^o \subset \Aff^k$ be the locally closed locus where two coordinates coincide
if and only if their indices lie in the same block of $\mathcal{P}$. Ordering the blocks
identifies $D_{\mathcal{P}}^o$ with $\Conf_r(\C)$. The setwise stabilizer
$H_{\mathcal{P}} \subset H$ of $\mathcal{P}$---the preimage of $\Stab_{S_k}(\mathcal{P})$ under
$H \to S_k$---is a finite-index closed subgroup of $H$, hence reductive, and acts on the $r$
blocks by permutations. We obtain a $T$-equivariant stack isomorphism
\[
  \biggl[\Bigl(\bigsqcup_{\mathcal{P}' \in H\mathcal{P}} D_{\mathcal{P}'}^o\Bigr)\Big/ H\biggr]
  \cong \bigl[\Conf_r(\C)/H_{\mathcal{P}}\bigr].
\]
Since $r < k$, the induction hypothesis applies to $[\Conf_r(\C)/H_{\mathcal{P}}]$. Each
difference $D_{\le r} \setminus D_{\le r-1}$ is a finite disjoint union of the open-and-closed
orbits $\bigsqcup_{\mathcal{P}' \in H\mathcal{P}} D_{\mathcal{P}'}^o$ (their boundaries consist
solely of further coordinate collisions). Applying Lemma~\ref{lem:permanence}(2) along the
filtration shows that $[D_{\le k-1}/H]$ satisfies the universal spectrum K\"unneth property.
Applying Lemma~\ref{lem:permanence}(1) to the closed substack
$[D_{\le k-1}/H] \hookrightarrow [\Aff^k/H]$ and its open complement $[\Conf_k(\C)/H]$
completes the induction.

\emph{Step 3: Lifting to $\mathcal{Z}_{\mathbf{v},\boldsymbol{\tau}}^{Q^l}$.}
By Proposition~\ref{prop:stratum-conf},
$[\mathfrak{g}_{\mathbf{v},\boldsymbol{\tau}}/(T \times G_{\mathbf{v}})] \cong [\Conf_K(\C)/\wh{S}_{\boldsymbol{\tau}}]$
over $BT$, so the base stack $[\mathfrak{g}_{\mathbf{v},\boldsymbol{\tau}}/G_{\mathbf{v}}]$
with its $T$-action satisfies the universal spectrum K\"unneth property. By
Lemma~\ref{lem:incidence-bundle} and Lemma~\ref{lem:permanence}(3), the property lifts to the
vector bundle $\mathcal{Z}_{\mathbf{v},\boldsymbol{\tau}}^{Q^l}$.
\end{proof}

\subsection{Proof of the K\"unneth theorems}

\begin{theorem}\label{thm:incidence-kunneth}
For every $\mathbf{v} \in \N^I$, the classical incidence stack $\mathcal{Z}_{\mathbf{v}}^{Q^l}$
satisfies the universal spectrum K\"unneth property.
\end{theorem}

\begin{proof}
Put $\mathfrak{g}_{\mathbf{v},\le -1} = \varnothing$ and pull the reduced closed filtration of
Proposition~\ref{prop:frontier} back scheme-theoretically along
$\pi\colon \mathcal{Z}_{\mathbf{v}}^{Q^l} \to [\mathfrak{g}_{\mathbf{v}}/G_{\mathbf{v}}]$:
\[
  \mathcal{Z}_{\mathbf{v},\le d}^{Q^l} := \pi^{-1}\bigl([\mathfrak{g}_{\mathbf{v},\le d}/G_{\mathbf{v}}]\bigr),
  \qquad
  \mathcal{Z}_{\mathbf{v},d}^{Q^l} := \mathcal{Z}_{\mathbf{v},\le d}^{Q^l} \setminus \mathcal{Z}_{\mathbf{v},\le d-1}^{Q^l}.
\]
Because $\mathfrak{g}_{\mathbf{v}}$ is reduced, the top piece equals
$\mathcal{Z}_{\mathbf{v}}^{Q^l}$ scheme-theoretically. By the frontier condition, the reduced
strata of dimension $d$ in $\mathfrak{g}_{\mathbf{v}}$ are pairwise disjoint and open-and-closed
inside $\mathfrak{g}_{\mathbf{v},\le d} \setminus \mathfrak{g}_{\mathbf{v},\le d-1}$. Hence each
difference $\mathcal{Z}_{\mathbf{v},d}^{Q^l}$ is scheme-theoretically a finite disjoint union of
the vector-bundle strata $\mathcal{Z}_{\mathbf{v},\boldsymbol{\tau}}^{Q^l}$ from
Proposition~\ref{prop:strata-kunneth}, and therefore satisfies the universal spectrum K\"unneth
property by Lemma~\ref{lem:permanence}(2). Applying Lemma~\ref{lem:permanence}(2) along the
filtration from the empty substack upward proves the theorem.
\end{proof}

\begin{theorem}\label{thm:preproj-kunneth}
For any dimension vectors $\mathbf{v}_1, \mathbf{v}_2 \in \N^I$, the external-product map
\[
  \kappa_{\mathbf{v}_1,\mathbf{v}_2}\colon
  K_T(\mathcal{Y}_{\mathbf{v}_1}^{\ov{Q}}) \otimes_{R(T)} K_T(\mathcal{Y}_{\mathbf{v}_2}^{\ov{Q}})
  \longrightarrow
  K_T(\mathcal{Y}_{\mathbf{v}_1}^{\ov{Q}} \times \mathcal{Y}_{\mathbf{v}_2}^{\ov{Q}})
\]
is an isomorphism of $R(T)$-modules.
\end{theorem}

\begin{proof}
Apply Theorem~\ref{thm:incidence-kunneth} to $\mathcal{Z}_{\mathbf{v}_1}^{Q^l}$ with test stack
$\mathcal{W} = \mathcal{Z}_{\mathbf{v}_2}^{Q^l}$. By Lemma~\ref{lem:pi0-tensor}, taking $\pi_0$
shows that the bottom arrow of~\eqref{eq:kunneth-square} is an isomorphism for $k = 2$. Its top
arrow $\kappa_{\mathbf{v}_1,\mathbf{v}_2}$ is therefore an isomorphism.
\end{proof}

\begin{corollary}\label{cor:k-fold-kunneth}
For any finite tuple of dimension vectors $(\mathbf{v}_j)_{j=1}^k$, external product induces an
isomorphism of $R(T)$-modules
\[
  \bigotimes_{j=1}^k K_T(\mathcal{Y}_{\mathbf{v}_j}^{\ov{Q}})
  \xrightarrow{\;\sim\;}
  K_T\!\left(\prod_{j=1}^k \mathcal{Y}_{\mathbf{v}_j}^{\ov{Q}}\right),
\]
where the tensor product is over $R(T)$ and $T$ acts diagonally on the product.
\end{corollary}

\begin{proof}
For $k = 0$ the map is $\Id_{R(T)}$. For $k \ge 1$, apply Theorem~\ref{thm:incidence-kunneth} to
$\mathcal{Z}_{\mathbf{v}_1}^{Q^l}$ with test stack $\prod_{j=2}^k \mathcal{Z}_{\mathbf{v}_j}^{Q^l}$
equipped with its diagonal $T$-action. Induction on $k$ and Lemma~\ref{lem:pi0-tensor} show that
the bottom arrow of~\eqref{eq:kunneth-square} is an isomorphism, and the commutative square gives
the claim.
\end{proof}

\section{Integral slope factorization for the twisted preprojective Hall algebra}\label{sec:slope}

We construct the slope factors inside $\mathcal{A}_Q^{+,\mathrm{twist}}$ over $R(T)$ and deduce
their integral ordered factorization by combining the catty-corner semiorthogonal decomposition
with Corollary~\ref{cor:k-fold-kunneth}.

\subsection{Slope windows and shuffle degree bounds}

Let $A_Q = (A_{ij})_{i,j\in I}$ be the adjacency matrix of $Q$, with entries
$A_{ij} = \#\{e\in E : i \to j\}$. For $\mathbf{a},\mathbf{b} \in \R^I$, put
\[
  \mathbf{a} \cdot \mathbf{b} = \sum_{i\in I} a_i b_i,
  \qquad
  (\mathbf{a},\mathbf{b})_Q = \sum_{i,j\in I} A_{ij} a_i b_j.
\]
Whenever $\mathbf{v} \neq \mathbf{0}$, the diagonal central torus $\C^* \subset G_{\mathbf{v}}$
acts trivially on $\Rep_{\ov{Q}}(\mathbf{v})$, yielding central-character decompositions
\[
  D^b\Coh_T(\mathcal{Y}_{\mathbf{v}}^{\ov{Q}})
  = \bigoplus_{d\in\Z} D^b\Coh_T(\mathcal{Y}_{\mathbf{v}}^{\ov{Q}})_d,
  \qquad
  K_T(\mathcal{Y}_{\mathbf{v}}^{\ov{Q}})
  = \bigoplus_{d\in\Z} K_T(\mathcal{Y}_{\mathbf{v}}^{\ov{Q}})_d,
\]
in which every object has finite central-weight support. Call $\mathbf{v}$ the \emph{dimension
degree} and $d$ the \emph{central degree}. For $\mathbf{k} \in \N^I$ with
$\mathbf{0} \le \mathbf{k} \le \mathbf{v}$, let $\lambda_{\mathbf{k}} \in N(\mathbf{v})$ have
entries $(1^{k_i}, 0^{v_i - k_i})$ at vertex $i$.

\begin{definition}\label{def:slope-window}
For $\mathbf{m} \in \R^I$ and $\mathbf{v} \neq \mathbf{0}$, let $\mathbb{W}(\mathbf{v};\mathbf{m})$
be the full thick $\Rep(T)$-linear subcategory of $D^b\Coh_T(\mathcal{X}_{\mathbf{v}}^{\wt{Q}})$
generated by equivariant vector bundles $\mathcal{O} \otimes \Gamma$, where $\Gamma$ is a
finite-dimensional $G_{\mathbf{v}}$-representation whose $T_{\mathbf{v}}$-weights $\chi$ all
satisfy
\begin{equation}\label{eq:slope-ineq}
  \mathbf{m}\cdot\mathbf{k} - (\mathbf{v}-\mathbf{k}, \mathbf{k})_Q
  \le \langle \lambda_{\mathbf{k}}, \chi \rangle
  \le \mathbf{m}\cdot\mathbf{k} + (\mathbf{k}, \mathbf{v}-\mathbf{k})_Q
  \qquad (\mathbf{0} \le \mathbf{k} \le \mathbf{v}).
\end{equation}
Set $\mathbb{S}^{\mathrm{win}}(\mathbf{v};\mathbf{m}) = \MF_T^{\mathrm{gr}}(\mathbb{W}(\mathbf{v};\mathbf{m}), f_W)$,
and define the \emph{slope window module}
$\mathcal{B}_{\mathbf{m},\mathbf{v}}^{\mathrm{win}} \subset K_T(\mathcal{Y}_{\mathbf{v}}^{\ov{Q}})$
by
\begin{equation}\label{eq:window-mod}
  \mathcal{B}_{\mathbf{m},\mathbf{v}}^{\mathrm{win}}
  := \im\Bigl(K_0\bigl(\mathbb{S}^{\mathrm{win}}(\mathbf{v};\mathbf{m})\bigr)
              \longrightarrow K_T(\mathcal{Y}_{\mathbf{v}}^{\ov{Q}})\Bigr),
\end{equation}
where the arrow is induced by window inclusion followed by $\Theta^{-1}$ from~\eqref{eq:koszul-eq}.
In dimension zero set $\mathcal{B}_{\mathbf{m},\mathbf{0}}^{\mathrm{win}} = R(T)$, and assemble
$\mathcal{B}_{\mathbf{m}}^{\mathrm{win}} = \bigoplus_{\mathbf{v}\in\N^I} \mathcal{B}_{\mathbf{m},\mathbf{v}}^{\mathrm{win}}$.
\end{definition}

At $\mathbf{k} = \mathbf{v}$ both bounds in~\eqref{eq:slope-ineq} equal
$\mathbf{m}\cdot\mathbf{v}$, so the window has central degree $\mathbf{m}\cdot\mathbf{v}$ and
vanishes unless $\mathbf{m}\cdot\mathbf{v} \in \Z$. Proposition~\ref{prop:window-comp} below
identifies $\mathbb{S}^{\mathrm{win}}(\mathbf{v};\mathbf{m})$ with the twisted quasi-BPS
category $\mathbb{S}(\mathbf{v}; \mathbf{m}+\boldsymbol{\delta}(\mathbf{v}))$, and
Lemma~\ref{lem:external-windows} shows that the arrow in~\eqref{eq:window-mod} is a split
injection, so $\mathcal{B}_{\mathbf{m},\mathbf{v}}^{\mathrm{win}} \cong K_0(\mathbb{S}^{\mathrm{win}}(\mathbf{v};\mathbf{m}))$.

Let $j\colon \mathcal{Y}_{\mathbf{v}}^{\ov{Q}} \to \mathcal{X}_{\mathbf{v}}^{\ov{Q}}$ be the
derived moment-fibre morphism~\eqref{eq:preproj-stack}. Pushing forward along $j$ and pulling
back to the origin of $\Rep_{\ov{Q}}(\mathbf{v})$ defines the \emph{shuffle character map}
\begin{equation}\label{eq:shuffle-char}
  \iota_{\mathbf{v}}\colon
  K_T(\mathcal{Y}_{\mathbf{v}}^{\ov{Q}})
  \longrightarrow K_{T \times G_{\mathbf{v}}}(\pt)
  = R(T)[z_{ia}^{\pm 1}]^{W_{\mathbf{v}}}.
\end{equation}
For a nonzero symmetric Laurent polynomial $F \in R(T)[z_{ia}^{\pm 1}]^{W_{\mathbf{v}}}$ and
$\mathbf{0} \le \mathbf{k} \le \mathbf{v}$, let $\deg_{\mathbf{k}} F$ be the highest power of
a formal variable $s$ occurring in $F$ after replacing $z_{ia}$ by $s z_{ia}$ for
$1 \le a \le k_i$ (and set $\deg_{\mathbf{k}} 0 = -\infty$). Put $d = \mathbf{m}\cdot\mathbf{v}$.
If $d \in \Z$, let $\mathscr{P}_{\mathbf{m},\mathbf{v}} \subset R(T)[z_{ia}^{\pm 1}]^{W_{\mathbf{v}}}$
be the $R(T)$-submodule of homogeneous Laurent polynomials of total degree $d$ obeying
\begin{equation}\label{eq:shuffle-deg-bound}
  \deg_{\mathbf{k}} F \le \mathbf{m}\cdot\mathbf{k} + (\mathbf{k}, \mathbf{v}-\mathbf{k})_Q
  \qquad (\mathbf{0} \le \mathbf{k} \le \mathbf{v}),
\end{equation}
and set $\mathscr{P}_{\mathbf{m},\mathbf{v}} = 0$ if $d \notin \Z$. For rational $\mathbf{m}$,
these bounds characterize the slope space inside the fraction-field shuffle algebra
\cite[Definitions~3.3 and~3.6]{Neg23}.

\begin{lemma}\label{lem:char-in-P}
For every $\mathbf{m} \in \R^I$ and $\mathbf{v} \in \N^I$,
$\iota_{\mathbf{v}}(\mathcal{B}_{\mathbf{m},\mathbf{v}}^{\mathrm{win}}) \subset \mathscr{P}_{\mathbf{m},\mathbf{v}}$.
\end{lemma}

\begin{proof}
In degree $\mathbf{0}$ the map is $\Id_{R(T)}$. For $\mathbf{v} \neq \mathbf{0}$, by the Koszul
formula~\cite[Lemma~2.6]{PT25}, $Rj_* \mathcal{F}$ is obtained by taking the derived restriction
of $\Theta(\mathcal{F})$ to $\omega = 0$---where $f_W$ vanishes and $T_{\mathrm{gr}}$ acts
trivially---and unfolding the 2-periodic complex into a bounded complex by splitting along
$T_{\mathrm{gr}}$-weights. On generating window factorizations, derived restriction to
$\omega = 0$ and then to the origin agrees with ordinary restriction of vector bundles and
produces bounded complexes of allowed $G_{\mathbf{v}}$-representations. Because both derived
restrictions and every $T_{\mathbf{v}}$-weight-space functor on $D^b\Coh_T(BG_{\mathbf{v}})$ are
exact, the fibre cohomology of every object in the thick window is supported on weights
satisfying~\eqref{eq:slope-ineq}. Its Euler character is homogeneous of total degree
$\mathbf{m}\cdot\mathbf{v}$ and satisfies~\eqref{eq:shuffle-deg-bound}, as does every
$R(T)$-linear combination.
\end{proof}

\subsection{Weight comparison and closure under the twisted Hall product}

For $\mathbf{v} \in \N^I$, any vector $\mathbf{m} \in \R^I$ defines a Weyl-invariant weight
$\mathbf{m}_{\mathbf{v}} \in M(\mathbf{v})_{\R}^{W_{\mathbf{v}}}$ by repeating its $i$th
coordinate $v_i$ times (written simply $\mathbf{m}$ when clear). The restriction to $\supp(\mathbf{v})$
identifies $M(\mathbf{v})_{\R}^{W_{\mathbf{v}}} \cong \R^{\supp(\mathbf{v})}$. Define the
\emph{orientation shift} $\boldsymbol{\delta}(\mathbf{v}) \in \R^I$ by
\begin{equation}\label{eq:orientation-shift}
  \boldsymbol{\delta}(\mathbf{v})_i = \frac{1}{2}\sum_{j\in I} (A_{ij} - A_{ji}) v_j.
\end{equation}

\begin{proposition}[Window comparison]\label{prop:window-comp}
For every $\mathbf{m} \in \R^I$ and every $\mathbf{v} \neq \mathbf{0}$,
\[
  \mathbb{W}(\mathbf{v};\mathbf{m}) = \mathbb{M}\bigl(\mathbf{v};\, \mathbf{m}+\boldsymbol{\delta}(\mathbf{v})\bigr),
  \qquad
  \mathbb{S}^{\mathrm{win}}(\mathbf{v};\mathbf{m}) = \mathbb{S}\bigl(\mathbf{v};\, \mathbf{m}+\boldsymbol{\delta}(\mathbf{v})\bigr).
\]
\end{proposition}

\begin{proof}
Set $\Omega = \{(i,a) : i \in I,\, 1 \le a \le v_i\}$. For $S \subset \Omega$, let
$\lambda_S \in N(\mathbf{v})$ be the indicator cocharacter equal to $1$ on $S$ and $0$ on
$\Omega \setminus S$. Since the adjoint summand from the loops $\omega_i$ cancels the
Lie-algebra term in~\eqref{eq:n-lambda-P}, the tripled-quiver window width is
\[
  n_\lambda = \sum_{e:i\to j} \sum_{a=1}^{v_i} \sum_{b=1}^{v_j} |\lambda_{ia} - \lambda_{jb}|.
\]
Setting $k_i = \#\{a : (i,a) \in S\}$, a direct count gives
\[
  n_{\lambda_S} = (\mathbf{k}, \mathbf{v}-\mathbf{k})_Q + (\mathbf{v}-\mathbf{k}, \mathbf{k})_Q,
  \qquad
  \langle \lambda_S, \boldsymbol{\delta}(\mathbf{v}) \rangle
  = \frac{1}{2}\bigl((\mathbf{k}, \mathbf{v}-\mathbf{k})_Q - (\mathbf{v}-\mathbf{k}, \mathbf{k})_Q\bigr).
\]
By Weyl invariance of the weight set of $\Gamma$, the inequalities~\eqref{eq:slope-ineq} are
equivalent to
\[
  \bigl|\langle \lambda_S,\, \chi - \mathbf{m} - \boldsymbol{\delta}(\mathbf{v}) \rangle\bigr|
  \le \frac{1}{2} n_{\lambda_S}
  \qquad \text{for every } S \subset \Omega.
\]
For an arbitrary real cocharacter $\lambda$, list its distinct entries in decreasing order as
$c_1 > \dots > c_r$ and form the superlevel sets $S_t = \{x \in \Omega : \lambda_x \ge c_t\}$.
Then
\begin{equation}\label{eq:superlevel}
  \lambda = c_r \lambda_\Omega + \sum_{t=1}^{r-1} (c_t - c_{t+1}) \lambda_{S_t},
  \qquad
  n_\lambda = \sum_{t=1}^{r-1} (c_t - c_{t+1}) n_{\lambda_{S_t}},
\end{equation}
because every difference $(\lambda_{S_t})_x - (\lambda_{S_t})_y$ has the sign of
$\lambda_x - \lambda_y$ or vanishes. The bound for $S = \Omega$ kills the central term
$c_r \lambda_\Omega$, and the triangle inequality gives
$|\langle \lambda, \chi - \mathbf{m} - \boldsymbol{\delta}(\mathbf{v})\rangle| \le \frac{1}{2} n_\lambda$.
Taking indicator cocharacters yields the converse. This matches~\eqref{eq:all-weight-cond}, so
both the smooth windows and their graded factorization categories coincide.
\end{proof}

Now fix nonzero dimension vectors $\mathbf{v}_1, \mathbf{v}_2 \in \N^I$ with sum
$\mathbf{v} = \mathbf{v}_1 + \mathbf{v}_2$. Decompose $V_i = V_{1,i} \oplus V_{2,i}$, put
$G = G_{\mathbf{v}}$, $L = G_{\mathbf{v}_1} \times G_{\mathbf{v}_2}$, and let $P \subset G$ be
the parabolic subgroup preserving $V_{1,i}$. Let $\lambda$ be the antidominant cocharacter
acting with weight $1$ on $V_1$ and weight $0$ on $V_2$. With $R = \Rep_{\wt{Q}}(\mathbf{v})$,
the tripled Hall correspondence is
\[
  [R^\lambda/L] \xleftarrow{\;\;a\;\;} [R^{\lambda \ge 0}/P] \xrightarrow{\;\;b\;\;} [R/G],
\]
where $a$ projects onto diagonal blocks and $b$ is induced by inclusion. Write
$\beta_{i,r}^{(1)}$ ($1 \le r \le v_{1,i}$) and $\beta_{i,s}^{(2)}$ ($1 \le s \le v_{2,i}$)
for the standard gauge weights of the two blocks at vertex $i$, and define the cross-block
weight multisets (keeping multiplicities for multiple arrows):
\begin{align*}
  \mathscr{R} &= \{\beta_{i,r}^{(1)} - \beta_{i,s}^{(2)} : i\in I,\; 1 \le r \le v_{1,i},\; 1 \le s \le v_{2,i}\},\\
  \mathscr{U} &= \{\beta_{i,r}^{(1)} - \beta_{j,s}^{(2)} : e\colon i\to j,\; 1 \le r \le v_{1,i},\; 1 \le s \le v_{2,j}\},\\
  \mathscr{V} &= \{\beta_{i,r}^{(2)} - \beta_{j,s}^{(1)} : e\colon i\to j,\; 1 \le r \le v_{2,i},\; 1 \le s \le v_{1,j}\}.
\end{align*}
Let $N^\vee$ be the conormal $(P \times T)$-representation of $R^{\lambda \ge 0} \subset R$.
Restricted to $L \times T$,
\begin{equation}\label{eq:conormal-N}
  N^\vee = \bigoplus_{i\in I} q^{-1}\Hom(V_{2,i}, V_{1,i})
           \oplus \bigoplus_{e:i\to j} \Bigl(t_e \Hom(V_{2,j}, V_{1,i})
                                             \oplus \frac{q}{t_e} \Hom(V_{2,i}, V_{1,j})\Bigr),
\end{equation}
with gauge weights $\mathscr{R} \sqcup \mathscr{U} \sqcup (-\mathscr{V})$. Put
$r = \sum_i v_{1,i} v_{2,i}$, $b_e = v_{1,j} v_{2,i}$ for $e\colon i\to j$, and
$b_0 = \sum_e b_e$. Adding the gauge weights of~\eqref{eq:twisted-det} and~\eqref{eq:theta-prime}
cancels $\pm \sum_{\alpha\in\mathscr{R}} \alpha$ and leaves
\begin{equation}\label{eq:tau-weight}
  \tau = \sum_{\nu \in \mathscr{V}} \nu
       = \sum_{e:i\to j}\left(v_{1,j}\sum_{r=1}^{v_{2,i}} \beta_{i,r}^{(2)}
                              - v_{2,i}\sum_{s=1}^{v_{1,j}} \beta_{j,s}^{(1)}\right),
\end{equation}
together with the coefficient character $q^r \prod_e t_e^{b_e}$ and cohomological shift $[2r - b_0]$.

\begin{lemma}[Smooth twisted Hall containment]\label{lem:smooth-hall-contain}
For every $\mathbf{m} \in \R^I$, the twisted tripled Hall functor
$H_\lambda^{\mathcal{X},\tau}(-) := Rb_*(La^*(-) \otimes \C_\tau)$ sends the external smooth
window generated by
$\mathbb{M}(\mathbf{v}_1; \mathbf{m}+\boldsymbol{\delta}(\mathbf{v}_1)) \boxtimes
 \mathbb{M}(\mathbf{v}_2; \mathbf{m}+\boldsymbol{\delta}(\mathbf{v}_2))$
into $\mathbb{M}(\mathbf{v}_1 + \mathbf{v}_2; \mathbf{m}+\boldsymbol{\delta}(\mathbf{v}_1+\mathbf{v}_2))$.
The same containment holds $\wt{T}$-equivariantly in $\Perf_{\wt{T}}$.
\end{lemma}

\begin{proof}
Let $\chi_1, \chi_2$ be generating dominant highest weights of the two block windows and set
$\chi = \chi_1 + \chi_2$. Let $B \subset P$ be the upper-triangular Borel subgroup, and write
$\mathcal{L}_B(\nu) = G \times^B \C_\nu$. Relative Borel--Weil along $G/B \to G/P$ yields
$G \times^P \Gamma_L(\chi)$ from $\mathcal{L}_B(\chi)$. Since $\tau$ is a character of $P$,
the Koszul resolution of the incidence subbundle on $G/P$ has terms
\[
  \mathcal{O}_R \otimes R\Gamma\Bigl(G/B,\, \mathcal{L}_B(\chi + \tau) \otimes \bigwedge^p (G \times^B N^\vee)\Bigr)[p],
  \qquad 0 \le p \le \rk\,N^\vee.
\]
Filtering $\bigwedge^p N^\vee$ by a $B$-stable weight flag and applying Borel--Weil--Bott
produces terms that are coefficient twists of $\Gamma_G(\gamma^+)[p - \ell(w)]$, where
\begin{equation}\label{eq:bwb-gamma}
  \gamma^+ = w(\gamma + \rho_{\mathbf{v}}) - \rho_{\mathbf{v}},
  \qquad
  \gamma = \chi + \sum_{\alpha\in\mathscr{R}} \epsilon_\alpha \alpha
                + \sum_{\upsilon\in\mathscr{U}} \epsilon_\upsilon \upsilon
                + \sum_{\nu\in\mathscr{V}} (1 - \epsilon_\nu)\nu,
\end{equation}
with each $\epsilon \in \{0,1\}$ (singular $\gamma + \rho_{\mathbf{v}}$ gives zero. Otherwise
$w$ sends $\gamma + \rho_{\mathbf{v}}$ into the dominant chamber).

Put $d_a = \mathbf{m}_{\mathbf{v}_a} + \boldsymbol{\delta}(\mathbf{v}_a)$,
$d = \mathbf{m}_{\mathbf{v}} + \boldsymbol{\delta}(\mathbf{v})$, and
$\eta_a = \chi_a + \rho_{\mathbf{v}_a} - d_a \in \mathcal{P}_{\mathbf{v}_a}$. Direct counting
of roots and cross-block arrows gives
\[
  \rho_{\mathbf{v}} - \rho_{\mathbf{v}_1} - \rho_{\mathbf{v}_2} = -\frac{1}{2}\sum_{\alpha\in\mathscr{R}} \alpha,
  \qquad
  d - d_1 - d_2 = \frac{1}{2}\left(\sum_{\upsilon\in\mathscr{U}} \upsilon + \sum_{\nu\in\mathscr{V}} \nu\right),
\]
and $\mathcal{P}_{\mathbf{v}}$ is the Minkowski sum of $\mathcal{P}_{\mathbf{v}_1} + \mathcal{P}_{\mathbf{v}_2}$
with the segments $[-\beta/2, \beta/2]$ for $\beta \in \mathscr{R} \sqcup \mathscr{U} \sqcup \mathscr{V}$.
Therefore
\[
  \gamma + \rho_{\mathbf{v}} - d
  = \eta_1 + \eta_2
    + \sum_{\alpha\in\mathscr{R}} \Bigl(\epsilon_\alpha - \frac{1}{2}\Bigr)\alpha
    + \sum_{\upsilon\in\mathscr{U}} \Bigl(\epsilon_\upsilon - \frac{1}{2}\Bigr)\upsilon
    + \sum_{\nu\in\mathscr{V}} \Bigl(\frac{1}{2} - \epsilon_\nu\Bigr)\nu
  \in \mathcal{P}_{\mathbf{v}}.
\]
Weyl invariance gives $\gamma^+ + \rho_{\mathbf{v}} - d = w(\gamma + \rho_{\mathbf{v}} - d) \in \mathcal{P}_{\mathbf{v}}$.
Taking cones along the Koszul and weight filtrations places the image of every generating
bundle inside the target window, and passing to cones and retracts proves containment on the
entire thick subcategory. Because $H_\lambda^{\mathcal{X},\tau}$ commutes with
$T_{\mathrm{gr}}$-character twists and $N^\vee$ has fixed $T_{\mathrm{gr}}$-weights, the same
containment holds in $\Perf_{\wt{T}}$.
\end{proof}

\begin{proposition}[Integral window subalgebras]\label{prop:window-subalg}
For every slope $\mathbf{m} \in \R^I$, the module $\mathcal{B}_{\mathbf{m}}^{\mathrm{win}}$ is
a subalgebra of $\mathcal{A}_Q^{+,\mathrm{twist}}$. More precisely, twisted coherent Hall
induction maps the external product of
$\Theta^{-1}\mathbb{S}(\mathbf{v}_1; \mathbf{m}+\boldsymbol{\delta}(\mathbf{v}_1))$ and
$\Theta^{-1}\mathbb{S}(\mathbf{v}_2; \mathbf{m}+\boldsymbol{\delta}(\mathbf{v}_2))$ into
$\Theta^{-1}\mathbb{S}(\mathbf{v}_1+\mathbf{v}_2; \mathbf{m}+\boldsymbol{\delta}(\mathbf{v}_1+\mathbf{v}_2))$.
\end{proposition}

\begin{proof}
A zero block acts by the coefficient ring $R(T)$. For nonzero blocks, upper triangularity gives
$b^* f_W = a^*(f_{W,1} + f_{W,2})$. By external multiplicativity of Koszul kernels
(Section~\ref{sec:dim-red}), $\Theta_\lambda$ sends the external product of generating window
objects to the graded tensor product of generating window factorizations, which carries the sum
potential (with one common $T_{\mathrm{gr}}$) and underlying bundles in the external smooth
window. By Lemmas~\ref{lem:smooth-hall-contain} and~\ref{lem:transfer}, its twisted Hall image
lies in the target critical window. Biexactness extends containment over cones and retracts in
each variable. Under~\eqref{eq:hall-compat}--\eqref{eq:theta-prime}, the determinant shift
produces precisely~\eqref{eq:tau-weight} together with $q^r \prod_e t_e^{b_e}[2r - b_0]$.
Coefficient character twists and shifts preserve the window. Taking $K_0$ completes the proof.
\end{proof}

The next example shows why the twisted product $*_{\mathrm{int}}$ cannot be replaced by the
ordinary Hall product $*$.

\begin{example}\label{ex:one-vertex-no-arrows}
Let $Q$ have one vertex and no arrows, and consider dimensions $(1,1)$. Here $f_W = 0$, and the
slope-zero window $\mathbb{S}(\mathbf{v}; 0)$ allows only trivial gauge weights. Take the two
even structure sheaves $\mathcal{O}_{\mathcal{X}_1^{\wt{Q}}}$ placed in the even slot of
$\MF_T^{\mathrm{gr}}(\mathcal{X}_1^{\wt{Q}}, 0)$ (their images under $\Theta^{-1}$ are the
augmentation modules on $\mathcal{Y}_1^{\ov{Q}}$), and write $x = z_1/z_2$ on a coordinate flag.
The ordinary Hall image has fibre Euler character
\[
  \chi\bigl(\PP^1,\, (-q/x)(1 - x/q)\bigr) = 1 - q[\Gamma_{\GL_2}(-1,1)].
\]
Every object in the slope-zero window has gauge-trivial fibre cohomology in each degree---a
property preserved under cones and retracts---so the ordinary product leaves the window. For
$*_{\mathrm{int}}$, the extra twisted determinant $\det(U)[1]$ contributes $-x$, cancelling the
gauge twist. On $\PP^1 \times \gl_2$, the incidence divisor $A(L) \subset L$ is cut out by the
map $L \to \C^2/L$; up to coefficient characters and shifts, its two Koszul terms on the flag
are $\mathcal{O}$ and $\Omega_{\PP^1}^1$. Since
$R\Gamma(\PP^1, \mathcal{O}) = \C$ and $R\Gamma(\PP^1, \Omega_{\PP^1}^1) = \C[-1]$ are
gauge-trivial, their pushforwards exhibit the twisted Hall object inside the window, with fibre
Euler character $\chi(\PP^1, q - x) = 1 + q$.
\end{example}

\subsection{Semiorthogonal decomposition for a catty-corner curve}

Fix $\mathbf{v} \neq \mathbf{0}$ and a continuous curve $\mu\colon \R \to \R^I$ whose
coordinates $\mu_i$ are strictly increasing and satisfy
\begin{equation}\label{eq:catty-corner}
  \lim_{t\to -\infty} \mu_i(t) = -\infty,
  \qquad
  \lim_{t\to +\infty} \mu_i(t) = +\infty.
\end{equation}
Set $D = \Rep_{\ov{Q}}(\mathbf{v})$ and $V = D \oplus \mathfrak{g}_{\mathbf{v}} = \Rep_{\wt{Q}}(\mathbf{v})$.
For any representation $U$ with symmetric weight multiset, write
\[
  Z(U) = \frac{1}{2}\sum_{\beta \in \mathrm{wt}(U)} [0,\beta],
  \qquad
  \mathcal{P}^D = Z(D),
\]
so $\mathcal{P}_{\mathbf{v}} = Z(V) = \mathcal{P}^D + Z(\mathfrak{g}_{\mathbf{v}})$. For
$\lambda \in N(\mathbf{v})_{\R}$, superscripts $\lambda$, $\lambda > 0$, and $\lambda < 0$
select weights by the sign of their pairing with $\lambda$. Define
\[
  v_\lambda = \frac{1}{2}\sum_{\substack{\beta \in \mathrm{wt}(D)\\ \langle \lambda,\beta \rangle > 0}} \beta,
  \qquad
  \mathcal{P}_\lambda^D = Z(D^\lambda),
  \qquad
  (M_\lambda)_{ia} = \mu_i(-\lambda_{ia}),
  \qquad
  c_\lambda = \boldsymbol{\delta}(\mathbf{v}) + M_\lambda - v_\lambda.
\]
By symmetry of $\mathrm{wt}(D)$, the face of $\mathcal{P}^D$ minimizing $\langle \lambda, - \rangle$
is
\begin{equation}\label{eq:min-face}
  \Face_{\min,\lambda}(\mathcal{P}^D) = -v_\lambda + \mathcal{P}_\lambda^D.
\end{equation}
Define the strictly convex potential
\[
  \Psi_i(z) = \int_{\mu_i(0)}^z \mu_i^{-1}(s)\,ds,
  \qquad
  \Psi(z) = \sum_{i,a} \Psi_i(z_{ia}),
  \qquad
  E(\lambda) = \Psi(M_\lambda).
\]
Each $\Psi_i$ is $C^1$, strictly convex, and coercive with unique minimum zero because
$\Psi_i' = \mu_i^{-1}$ is a strictly increasing homeomorphism. By Weyl invariance of $\Psi$ and
the supporting-plane inequality at $M_{\lambda'}$, where $\nabla\Psi = -\lambda'$,
\begin{equation}\label{eq:supporting-plane}
  \langle \lambda',\, \sigma M_\lambda - M_{\lambda'} \rangle
  \ge E(\lambda') - E(\lambda)
  \qquad (\sigma \in W_{\mathbf{v}}),
\end{equation}
with equality if and only if $\sigma\lambda = \lambda'$.

\begin{lemma}\label{lem:cell-partition}
Every real weight $w \in M(\mathbf{v})_{\R}$ belongs to a unique cell $c_\lambda + \mathcal{P}_\lambda^D$.
\end{lemma}

\begin{proof}
The strictly convex function $F_w(p) = \Psi(w - \boldsymbol{\delta}(\mathbf{v}) - p)$ has a
unique minimizer $p$ on the compact convex set $\mathcal{P}^D$. Putting
$\lambda_{ia} = -\mu_i^{-1}(w_{ia} - \boldsymbol{\delta}(\mathbf{v})_i - p_{ia})$ gives
$\nabla F_w(p) = \lambda$, so the first-order optimality criterion is
$p \in \Face_{\min,\lambda}(\mathcal{P}^D)$. By~\eqref{eq:min-face}, this is equivalent to
$w \in c_\lambda + \mathcal{P}_\lambda^D$. Conversely, any such expression satisfies the
first-order condition, hence recovers the same minimizer $p$ and label $\lambda$.
\end{proof}

\begin{lemma}\label{lem:dom-antidom}
Every dominant weight has an antidominant cell label. Conversely, if $\lambda$ is antidominant
and $w \in c_\lambda + \mathcal{P}_\lambda^D$ is dominant for the Levi subgroup $G_{\mathbf{v}}^\lambda$,
then $w$ is dominant for $G_{\mathbf{v}}$.
\end{lemma}

\begin{proof}
Write $w = \boldsymbol{\delta}(\mathbf{v}) + M_\lambda + p$, where $p$ minimizes
$\langle \lambda, - \rangle$ on $\mathcal{P}^D$. Swapping coordinates $a < b$ at vertex $i$
preserves $\mathcal{P}^D$ and gives $(\lambda_{ia} - \lambda_{ib})(p_{ib} - p_{ia}) \ge 0$.
Thus $\lambda_{ia} > \lambda_{ib}$ implies $p_{ia} \le p_{ib}$ and
$\mu_i(-\lambda_{ia}) < \mu_i(-\lambda_{ib})$, so $w_{ia} < w_{ib}$. Interchanging $a,b$ gives
$\lambda_{ia} < \lambda_{ib} \implies w_{ia} > w_{ib}$. Since dominant weights have
nondecreasing coordinates, both statements follow (using Levi dominance when
$\lambda_{ia} = \lambda_{ib}$).
\end{proof}

\begin{lemma}\label{lem:finite-sublevel}
For every $B \ge 0$, only finitely many labels $\lambda \in N(\mathbf{v})_{\R}$ with
$E(\lambda) \le B$ have cells $c_\lambda + \mathcal{P}_\lambda^D$ containing an integral weight.
\end{lemma}

\begin{proof}
When $E(\lambda) \le B$, every weight of the cell lies in the compact set
$\boldsymbol{\delta}(\mathbf{v}) + \{\Psi \le B\} + \mathcal{P}^D$, which contains only
finitely many lattice points. Each determines a unique label by Lemma~\ref{lem:cell-partition}.
\end{proof}

\begin{lemma}[Combinatorial weight bound]\label{lem:comb-bound}
Let $\lambda, \lambda' \in N(\mathbf{v})_{\R}$ be antidominant, and let $w = c_\lambda + u$ and
$w' = c_{\lambda'} + u'$ with $u \in \mathcal{P}_\lambda^D$ and $u' \in \mathcal{P}_{\lambda'}^D$.
Let $J$ be any subset of the labelled occurrences of strictly negative $\lambda$-weights of $V$,
and set $v_J = \sum_{\beta \in J} \beta$. For any $\sigma \in W_{\mathbf{v}}$, put
$z = \sigma(w - v_J + \rho) - \rho$. Then
\begin{equation}\label{eq:comb-bound}
  \langle \lambda',\, z - w' \rangle
  \ge \langle \lambda',\, \sigma M_\lambda - M_{\lambda'} \rangle
  \ge E(\lambda') - E(\lambda),
\end{equation}
and the second inequality is strict unless $\sigma\lambda = \lambda'$.
\end{lemma}

\begin{proof}
Put $\rho_\lambda = \frac{1}{2}\sum_{\alpha \in \mathrm{wt}(\mathfrak{g}_{\mathbf{v}}): \langle \lambda,\alpha \rangle < 0} \alpha$.
Then $\rho - \rho_\lambda$ is the Levi half-sum and $u + \rho - \rho_\lambda \in Z(V^\lambda)$.
Pairing each strictly negative $\lambda$-weight $\beta$ of $V$ with $-\beta$ yields the moving
segment $[\beta/2, -\beta/2]$ in $Z(V)$. The sum of their minimizing endpoints is
$-v_\lambda + \rho_\lambda$. For $\beta \in J$, replacing the minimizing endpoint $\beta/2$ by
$-\beta/2$ adds $-\beta$. Hence $h := u - v_\lambda - v_J + \rho \in Z(V)$.

By Weyl invariance of $Z(V)$,
$\langle \lambda', \sigma h \rangle \ge \langle \lambda', -v_{\lambda'} + \rho_{\lambda'} \rangle$.
Since $\boldsymbol{\delta}(\mathbf{v})$ is Weyl invariant,
\begin{align*}
  \langle \lambda', z - w' \rangle
  &= \langle \lambda', \sigma M_\lambda - M_{\lambda'} \rangle
     + \langle \lambda', \sigma h - \rho + v_{\lambda'} - u' \rangle \\
  &\ge \langle \lambda', \sigma M_\lambda - M_{\lambda'} \rangle
     + \langle \lambda', \rho_{\lambda'} - \rho \rangle
   = \langle \lambda', \sigma M_\lambda - M_{\lambda'} \rangle,
\end{align*}
using $\langle \lambda', u' \rangle = \langle \lambda', \rho - \rho_{\lambda'} \rangle = 0$.
Applying~\eqref{eq:supporting-plane} yields~\eqref{eq:comb-bound}.
\end{proof}

\subsubsection{Smooth categorical decomposition}

Temporarily omit $T$. Write $X = [V/G_{\mathbf{v}}]$, $\Gamma_X(w) = \mathcal{O}_X \otimes \Gamma_{G_{\mathbf{v}}}(w)$,
and similarly $\Gamma_{X^\lambda}(w)$ for the Levi group $G_{\mathbf{v}}^\lambda$. For
antidominant $\lambda \in N(\mathbf{v})_{\R}$, let $\mathbb{M}_\lambda \subset \Perf(X^\lambda)$
be the thick subcategory generated by $\Gamma_{X^\lambda}(w)$ for Levi-dominant integral
$w \in c_\lambda + \mathcal{P}_\lambda^D$. The support function of $\mathcal{P}_\lambda^D$ is
\[
  \max_{p \in \mathcal{P}_\lambda^D} \langle \nu, p \rangle
  = \frac{1}{2}\Bigl(\langle \nu, ((\Rep_{\wt{Q}}(\mathbf{v})^\lambda)^\vee)^{\nu > 0} \rangle
                     - \langle \nu, ((\mathfrak{g}_{\mathbf{v}}^\lambda)^\vee)^{\nu > 0} \rangle\Bigr).
\]
Because the cell is Levi-Weyl-invariant and the weights of $\Gamma_{G_{\mathbf{v}}^\lambda}(w)$
lie in the convex hull of the Levi orbit of $w$, the cell condition on $w$ is equivalent to the
all-weight condition, with highest-weight form $w + \rho - \rho_\lambda - c_\lambda \in Z(V^\lambda)$.

Define untwisted smooth Hall induction $H_\lambda^{\mathcal{X}}$ via any integral cocharacter
having the same ordered equality blocks as $\lambda$ (giving the same fixed and attracting
stacks and parabolic). By the Koszul filtration and Borel--Weil--Bott
\cite[Proposition~3.8]{HLS20}, \cite[Section~2.3.1]{BP26},
\begin{equation}\label{eq:bott-filtration}
  H_\lambda^{\mathcal{X}} \Gamma_{X^\lambda}(w)
  \simeq \left(\bigoplus_J \Gamma_X\bigl((w - v_J)^+\bigr)[|J| - \ell_J],\, d\right),
\end{equation}
where $J$ ranges over subsets of labelled occurrences of negative $\lambda$-weights as in
Lemma~\ref{lem:comb-bound}, singular $w - v_J + \rho$ are omitted, and otherwise
$(w - v_J)^+ = \sigma(w - v_J + \rho) - \rho$ is dominant with $\ell_J = \ell(\sigma)$. By
Lemma~\ref{lem:dom-antidom}, the term $J = \varnothing$ is $\Gamma_X(w)$ in degree zero.

\begin{proposition}[Smooth categorical decomposition]\label{prop:smooth-sod}
There is a semiorthogonal decomposition
\begin{equation}\label{eq:smooth-sod}
  \Perf(X) = \bigl\langle H_\lambda^{\mathcal{X}} \mathbb{M}_\lambda \bigr\rangle_\lambda,
\end{equation}
indexed by antidominant real cocharacters $\lambda \in N(\mathbf{v})_{\R}$ with
$\mathbb{M}_\lambda \neq 0$, ordered from left to right by decreasing energy $E(\lambda)$. Each
functor $H_\lambda^{\mathcal{X}}$ is fully faithful on $\mathbb{M}_\lambda$, distinct labels of
equal energy yield mutually orthogonal components, and every object of $\Perf(X)$ lies in the
subcategory generated by the finitely many components with $E(\lambda) \le B$ for some $B \ge 0$.
\end{proposition}

\begin{proof}
\emph{Adjunction.} For a surviving Bott term $z = (w - v_J)^+$ and a generating weight $w'$ of
$\mathbb{M}_{\lambda'}$, adjunction gives
\begin{equation}\label{eq:adjunction-vanish}
  \langle \lambda', z - w' \rangle > 0
  \implies
  \RHom_X\bigl(\Gamma_X(z),\, H_{\lambda'}^{\mathcal{X}} \Gamma_{X^{\lambda'}}(w')\bigr) = 0.
\end{equation}
Indeed, $\langle \lambda', z \rangle$ is the minimum $\lambda'$-weight of $\Gamma_G(z)$
($G = G_{\mathbf{v}}$). On the attracting stack, the target representation has weight
$\langle \lambda', w' \rangle$, while moving coordinate functions and positive exterior degrees
in the Lie-algebra cochains of the unipotent radical carry strictly negative weights. Hence the
adjunction complex has no weight zero~\cite[Section~2.3]{BP26}. For real labels, fix the
original $w,w'$ in their cells (each cell has finitely many integral weights, yielding finitely
many Bott terms), choose a rational cocharacter with the same ordered equality blocks close
enough to preserve all strict inequalities in~\eqref{eq:adjunction-vanish}, and clear
denominators. Since differences of weights in $\mathcal{P}_{\lambda'}^D$ have coordinate sum
zero on every equality block, the central-weight coincidences used below persist under this
replacement.

\emph{Orthogonality.} If $\lambda \neq \lambda'$ and $E(\lambda) \le E(\lambda')$, then
$\sigma\lambda \neq \lambda'$ for all $\sigma$ because both labels are antidominant.
Lemma~\ref{lem:comb-bound} yields~\eqref{eq:adjunction-vanish} for every Bott term, so
$\RHom_X(H_\lambda^{\mathcal{X}}\mathbb{M}_\lambda, H_{\lambda'}^{\mathcal{X}}\mathbb{M}_{\lambda'}) = 0$.
Equal-energy labels can be interchanged.

\emph{Full faithfulness.} Set $\lambda' = \lambda$. When $\sigma\lambda \neq \lambda$,
\eqref{eq:comb-bound} is strict. When $\sigma\lambda = \lambda$, its left side is
$\langle \lambda, \sigma(w - v_J + \rho) - \rho - w' \rangle = -\langle \lambda, v_J \rangle > 0$
for $J \neq \varnothing$. Only $J = \varnothing$ remains. Put $L = G^\lambda$,
$E_w = \Gamma_{X^\lambda}(w)$, and $p\colon V^{\lambda \ge 0} \to V^\lambda$. The
minimum-weight quotient $\pi_w\colon \Gamma_G(w) \twoheadrightarrow \Gamma_L(w)$ has weight
$\langle \lambda, w \rangle = \langle \lambda, w' \rangle$. Only exterior degree zero and
functions on $V^\lambda$ survive in the weight-zero part of the adjunction complex, giving
\[
  \RHom_X\bigl(\Gamma_X(w),\, H_\lambda^{\mathcal{X}} E_{w'}\bigr)
  = \bigl(\C[V^\lambda] \otimes \Hom(\Gamma_L(w), \Gamma_L(w'))\bigr)^L
  = \RHom_{X^\lambda}(E_w, E_{w'}).
\]
By relative Borel--Weil and augmentation of the Koszul resolution, the empty-term morphism
$\alpha_w\colon \Gamma_X(w) \to H_\lambda^{\mathcal{X}} E_w$ is adjoint to $\pi_w$. Because
every $J \neq \varnothing$ term in~\eqref{eq:bott-filtration} is left orthogonal to
$H_\lambda^{\mathcal{X}} E_{w'}$, precomposition with $\alpha_w$ identifies
$\RHom_X(H_\lambda^{\mathcal{X}} E_w, H_\lambda^{\mathcal{X}} E_{w'})$ with the displayed
complex. For a Levi morphism $\phi\colon E_w \to E_{w'}$, the adjoint of
$H_\lambda^{\mathcal{X}}(\phi) \circ \alpha_w$ is $p^*\phi \circ \pi_w$, which recovers $\phi$
on $V^\lambda$. Full faithfulness follows on generators and their thick closure.

\emph{Generation.} For $J \neq \varnothing$, let $\lambda'$ be the antidominant cell label of
$z = (w - v_J)^+$ (Lemmas~\ref{lem:cell-partition} and~\ref{lem:dom-antidom}). Taking $w' = z$
in the preceding inequalities rules out both $\lambda' = \lambda$ and
$E(\lambda') \ge E(\lambda)$ with $\lambda' \neq \lambda$. Thus every surviving
$J \neq \varnothing$ term has strictly lower energy $E(\lambda') < E(\lambda)$. Rotating the
Koszul triangle $\Gamma_X(w) \xrightarrow{\alpha_w} H_\lambda^{\mathcal{X}} E_w \to \Cone(\alpha_w)$
yields
\[
  \Cone(\alpha_w)[-1] \longrightarrow \Gamma_X(w) \longrightarrow H_\lambda^{\mathcal{X}} E_w,
\]
with strictly lower-energy terms on the left and energy $E(\lambda)$ on the right, matching the
order of decreasing energy. By Lemma~\ref{lem:finite-sublevel}, only finitely many labels meeting
the lattice satisfy $E \le E(\lambda)$. Induction on energy places $\Gamma_X(w)$ inside the
finite semiorthogonal subcategory generated by components with $E \le E(\lambda)$. Since the
bundles $\Gamma_X(w)$ generate $\Perf(X)$ and finite semiorthogonal extensions of
idempotent-complete components are closed under retracts, every object of $\Perf(X)$ admits a
finite filtration in the stated order.
\end{proof}

\subsubsection{Equivariance, potentials, and determinant shifts}

Write the distinct entries of an antidominant cocharacter $\lambda$ as $-t_1 > \dots > -t_k$
(equivalently $t_1 < \dots < t_k$), with block dimensions $\mathbf{v}_1,\dots,\mathbf{v}_k$.
On $X^\lambda = \prod_l \mathcal{X}_{\mathbf{v}_l}^{\wt{Q}}$ we take the diagonal coefficient
torus and one common grading $T_{\mathrm{gr}}$. The external smooth window is generated by
external products of the allowed block bundles and their $\wt{T}$-character twists. For the sum
of the block potentials, write $\mathbb{S}^{\mathrm{ext}}(\mathbf{v}_\bullet; \delta_\bullet)$
for the corresponding critical window.

\begin{theorem}[Categorical slope decomposition]\label{thm:cat-slope}
Let $\mu\colon \R \to \R^I$ be continuous with strictly increasing coordinates
satisfying~\eqref{eq:catty-corner}. Set
$\mathcal{S}_{\mu(t),\mathbf{v}} = \Theta_{\mathbf{v}}^{-1}\mathbb{S}(\mathbf{v}; \mu(t)+\boldsymbol{\delta}(\mathbf{v}))$
for $\mathbf{v} \neq \mathbf{0}$. Then
\begin{equation}\label{eq:cat-slope}
  D^b\Coh_T(\mathcal{Y}_{\mathbf{v}}^{\ov{Q}})
  = \Bigl\langle H_{\mathbf{v}_\bullet}^{\mathcal{Y},\mathrm{int}}
    \bigl(\mathcal{S}_{\mu(t_\bullet),\mathbf{v}_\bullet}^{\mathrm{ext}}\bigr)
    \Bigr\rangle_{\substack{\sum_j \mathbf{v}_j = \mathbf{v},\; \mathbf{v}_j \neq \mathbf{0}\\
                            t_1 < \dots < t_k}},
\end{equation}
where $\mathcal{S}_{\mu(t_\bullet),\mathbf{v}_\bullet}^{\mathrm{ext}}$ is the inverse Koszul
image of $\mathbb{S}^{\mathrm{ext}}(\mathbf{v}_\bullet; (\mu(t_j)+\boldsymbol{\delta}(\mathbf{v}_j))_j)$.
Each iterated twisted Hall functor in~\eqref{eq:cat-slope} is fully faithful on its indicated
window. Every object admits a finite filtration ordered from left to right by decreasing energy
\[
  \mathcal{E}(\mathbf{v}_\bullet, t_\bullet)
  = \sum_{j,i} v_{j,i} \left(t_j \mu_i(t_j) - \int_0^{t_j} \mu_i(s)\,ds\right).
\]
Distinct components of equal energy are mutually orthogonal, and zero components are omitted.
For $\mathbf{v} = \mathbf{0}$, the empty partition gives $D^b\Coh_T(\pt)$.
\end{theorem}

\begin{proof}
First lift~\eqref{eq:smooth-sod} to $\wt{T} = T \times T_{\mathrm{gr}}$. The proof of
Proposition~\ref{prop:smooth-sod} applies verbatim to the bundles $\Gamma_X(w) \otimes \eta$
for all characters $\eta$ of $\wt{T}$: the Hall map on derived Hom complexes is equivariant,
taking torus invariants is exact, and the equivariant Bott filtration has the same gauge
weights. Since $X$ is an affine representation quotient, these bundles generate
$\Perf_{\wt{T}}(X)$, so energy induction gives finite filtrations. The same argument applies to
a diagonal subtorus of the coefficient torus of a disjoint union of quivers. Every component
and every energy sublevel is closed under $\wt{T}$-character twists, which thickly generate the
tensor action of $\Perf_{\wt{T}}(\Aff^1)$.

To check the source hypothesis of Lemma~\ref{lem:transfer}, apply the $\wt{T}$-equivariant form
of Proposition~\ref{prop:smooth-sod} to the disjoint union of the block quivers with curve
$s \mapsto c_\lambda|_l - \boldsymbol{\delta}(\mathbf{v}_l) + s\mathbf{1}$ on copy $l$ (the
centre is read on $\supp(\mathbf{v}_l)$ and extended arbitrarily elsewhere). At the zero label,
the Hall map is the identity, the centre on copy $l$ is $c_\lambda|_l$, and the fixed polytope
is $\prod_l Z(\Rep_{\ov{Q}}(\mathbf{v}_l))$, so the zero-label component is $\mathbb{M}_\lambda$.

Write $f = f_W$ and $f_\lambda = f|_{X^\lambda}$. On the attracting correspondence, the trace
of a block-upper-triangular cyclic word equals the sum of its diagonal traces, so
$a^* f_\lambda = b^* f$ and $H_\lambda^{\mathcal{X}}$ is $\Perf_{\wt{T}}(\Aff^1)$-linear. Here
$a$ is smooth and $b$ factors as the regular embedding of the flag incidence bundle followed by
the proper smooth flag projection. Lemma~\ref{lem:transfer} transfers the order, full
faithfulness, and finite filtrations of~\eqref{eq:smooth-sod} to $\MF_T^{\mathrm{gr}}(X, f)$.

It remains to match the centres after dimensional reduction. As established in
Section~\ref{sec:prelim}, the iterated twisted Hall functor $H_{\mathbf{v}_\bullet}^{\mathcal{Y},\mathrm{int}}$
coincides with the single $k$-step parabolic functor $H_\lambda^{\mathcal{Y}}$ twisted by
$\bigotimes_{r < s} \mathcal{L}_{\mathbf{v}_r, \mathbf{v}_s}^{\mathrm{int}}$. Set
$\mathbf{a}_l = \sum_{r < l} \mathbf{v}_r$ and $\mathbf{b}_l = \sum_{r > l} \mathbf{v}_r$.
Maps from later blocks to earlier ones give $\det(\mathfrak{g}_{\mathbf{v}}^{\lambda > 0})$
block character $\mathbf{b}_l - \mathbf{a}_l$ and give
\begin{equation}\label{eq:v-lambda-block}
  v_\lambda|_l = \frac{1}{2}(A_Q + A_Q^{\mathsf{t}})(\mathbf{b}_l - \mathbf{a}_l).
\end{equation}
By~\eqref{eq:hall-compat}--\eqref{eq:theta-prime} applied to the multi-step cocharacter
$\lambda$, the ordinary preprojective source centre on block $l$ is
\begin{equation}\label{eq:ord-source-centre}
  c_\lambda|_l - (\mathbf{a}_l - \mathbf{b}_l)
  = \boldsymbol{\delta}(\mathbf{v})|_l + \mu(t_l) + \wh{\theta}_l,
  \qquad
  \wh{\theta}_l = \Bigl(\frac{1}{2}(A_Q + A_Q^{\mathsf{t}}) - \Id\Bigr)(\mathbf{a}_l - \mathbf{b}_l).
\end{equation}
The all-pairs determinant twist~\eqref{eq:twisted-det} contributes gauge weight
$\xi_l^+ = (\Id - A_Q^{\mathsf{t}})\mathbf{b}_l + (A_Q - \Id)\mathbf{a}_l$ on block $l$.
Expanding gives
\begin{equation}\label{eq:theta-minus-xi}
  \wh{\theta}_l - \xi_l^+
  = -\frac{1}{2}(A_Q - A_Q^{\mathsf{t}})(\mathbf{a}_l + \mathbf{b}_l)
  = -\boldsymbol{\delta}(\mathbf{v} - \mathbf{v}_l).
\end{equation}
Subtracting $\xi_l^+$ from~\eqref{eq:ord-source-centre} yields $\mu(t_l) + \boldsymbol{\delta}(\mathbf{v}_l)$.
Coefficient twists and cohomological shifts preserve the windows, so the induced functor is
$H_{\mathbf{v}_\bullet}^{\mathcal{Y},\mathrm{int}}$. Finally, the inverse-function area
identity gives $\Psi_i(\mu_i(t)) = t\mu_i(t) - \int_0^t \mu_i(s)\,ds$, and hence
$E(\lambda) = \mathcal{E}(\mathbf{v}_\bullet, t_\bullet)$.
\end{proof}

Each generator of $\mathbb{M}_\lambda$ has scalar weight
$\langle \mathbf{1}_l, w \rangle = \langle \mathbf{1}_l, c_\lambda \rangle$ on block $l$, since
every doubled-arrow weight internal to block $l$ pairs to zero with the scalar cocharacter
$\mathbf{1}_l$. After subtracting the integral determinant shifts, nonvanishing requires
$\mathbf{v}_l \cdot \mu(t_l) \in \Z$. Because $t \mapsto \mathbf{v}_l \cdot \mu(t)$ is a
strictly increasing bijection $\R \to \R$ for $\mathbf{v}_l \neq \mathbf{0}$, the integral
central degree uniquely fixes $t_l$. For $\mu(t) = t\mathbf{1}$, the centres after the
determinant shift recover the straight-line quasi-BPS decomposition of
\cite[Theorem~4.2 and Section~4.12]{PT25} at $\delta_{\mathbf{v}} = \boldsymbol{\delta}(\mathbf{v})$.
More generally, for $\mu_i(t) = b_i + a_i t$ with $b_i \in \Q$ and $a_i \in \Q_{>0}$,
\[
  c_\lambda = \boldsymbol{\delta}(\mathbf{v}) + \mathbf{b} - v_\lambda - (a_i \lambda_{ia})_{i,a},
  \qquad
  E(\lambda) = \frac{1}{2}\sum_{i,a} a_i \lambda_{ia}^2,
\]
and $\mathbf{v}_l \cdot \mu(t_l) \in \Z$ forces $t_l \in \Q$ on every nonzero block window,
recovering the centres and norm order of~\cite[Theorems~2.1.6 and~3.5.6]{BP26}.

\subsection{Grothendieck groups of external windows}

Write $X_r = \mathcal{X}_{\mathbf{v}_r}^{\wt{Q}}$, $Y_r = \mathcal{Y}_{\mathbf{v}_r}^{\ov{Q}}$,
$f_r = \Tr(W)_r$, and $\delta_r = \mathbf{m}_r + \boldsymbol{\delta}(\mathbf{v}_r)$. Using the
diagonal $T$-action, one common grading $T_{\mathrm{gr}}$, and the Koszul equivalence
$\Theta_{\mathrm{prod}}$ for the direct sum of the sections, set
\[
  \mathcal{S}_{\mathbf{m}_\bullet,\mathbf{v}_\bullet}^{\mathrm{ext}}
  = \Theta_{\mathrm{prod}}^{-1}\mathbb{S}^{\mathrm{ext}}(\mathbf{v}_\bullet; \delta_\bullet)
  \subset D^b\Coh_T\!\left(\prod_r Y_r\right)
\]
for the potential $\sum_r f_r$. A zero-dimensional factor is the unit $D^b\Coh_T(\pt)$ and may
be omitted.

\begin{lemma}[External products of windows]\label{lem:external-windows}
Put $\mathcal{C}_r = \mathcal{S}_{\mathbf{m}_r, \mathbf{v}_r}$. Each inclusion
$\mathcal{C}_r \hookrightarrow D^b\Coh_T(Y_r)$ induces a split injection of $R(T)$-modules
$K_0(\mathcal{C}_r) \hookrightarrow K_T(Y_r)$; in particular,
$K_0(\mathcal{S}_{\mathbf{m},\mathbf{v}}) \xrightarrow{\sim} \mathcal{B}_{\mathbf{m},\mathbf{v}}^{\mathrm{win}}$.
For any finite tuple, external product induces an isomorphism of $R(T)$-modules
\begin{equation}\label{eq:external-window-iso}
  \bigotimes_{r=1}^k K_0(\mathcal{C}_r)
  \xrightarrow{\;\sim\;}
  K_0\bigl(\mathcal{S}_{\mathbf{m}_\bullet,\mathbf{v}_\bullet}^{\mathrm{ext}}\bigr).
\end{equation}
\end{lemma}

\begin{proof}
On copy $r$ take the curve $\mu_r(s) = \mathbf{m}_r + s\mathbf{1}$. A label with parameters
$t_j$ has energy $\frac{1}{2}\sum_j |\mathbf{v}_j| t_j^2 \ge 0$. For $\mathbf{v}_r \neq \mathbf{0}$,
the only possible zero-energy component is the one-block window at $t = 0$, namely $\mathcal{C}_r$.
By Lemma~\ref{lem:finite-sublevel}, Theorem~\ref{thm:cat-slope} exhausts $D^b\Coh_T(Y_r)$ by
the finite semiorthogonal energy sublevels $E \le B$. Since $K_0$ commutes with filtered
unions, $K_T(Y_r)$ decomposes as the direct sum of the Grothendieck groups of all components.
Projecting onto the zero-energy summand thus gives a $R(T)$-splitting $K_0(\mathcal{C}_r) \hookrightarrow K_T(Y_r)$.

Now apply the same curves $\mu_r$ on the disjoint union of the $k$ copies of $Q$. The
equivariant proof of Theorem~\ref{thm:cat-slope} applies to the diagonal coefficient torus $T$.
At the zero label, the Hall map is the identity and the smooth polytope is the product of the
block polytopes, so the product's zero-energy component is
$\mathcal{S}_{\mathbf{m}_\bullet,\mathbf{v}_\bullet}^{\mathrm{ext}}$. Any tuple of labels
$(\alpha_r)_r$ defines a label on the disjoint union by merging equal parameters and ordering
the distinct ones. Because there are no arrows between distinct copies, the flag
correspondence, determinant twist, and Koszul kernel all factor across copies. The graded
tensor product of source factorizations carries the sum potential, and at any shared parameter
its terms are sums of external products of allowed bundles on the participating blocks.
Exactness and closure under retracts extend this from generators to windows, so external
product carries the tuple $(\alpha_r)_r$ into its merged component of energy
$\sum_r E_r(\alpha_r)$.

Let $p_{r,0}$ and $p_0$ denote projection onto the energy-zero summand (set to zero when that
component vanishes). We obtain a commutative square
\[
\begin{tikzcd}[column sep=large, row sep=large]
  \bigotimes_{r=1}^k K_T(Y_r)
  \arrow[r, "\boxtimes", "\sim"']
  \arrow[d, "\otimes_r p_{r,0}"']
  & K_T\!\left(\prod_{r=1}^k Y_r\right)
  \arrow[d, "p_0"] \\
  \bigotimes_{r=1}^k K_0(\mathcal{C}_r)
  \arrow[r, "\boxtimes"']
  & K_0\bigl(\mathcal{S}_{\mathbf{m}_\bullet,\mathbf{v}_\bullet}^{\mathrm{ext}}\bigr).
\end{tikzcd}
\]
The top arrow is an isomorphism by Corollary~\ref{cor:k-fold-kunneth}. Every tensor summand
other than $\bigotimes_r K_0(\mathcal{C}_r)$ has strictly positive total energy. The top
isomorphism therefore preserves the decomposition into zero-energy and positive-energy
summands, so its zero-energy block~\eqref{eq:external-window-iso} is an isomorphism. The empty
tuple gives $\Id_{R(T)}$.
\end{proof}

\subsection{Integral factorization and shuffle comparison}

\begin{theorem}\label{thm:int-fact}
Let $\mu\colon \R \to \R^I$ be continuous with strictly increasing coordinates
satisfying~\eqref{eq:catty-corner}. Ordered twisted Hall multiplication induces an isomorphism
of $R(T)$-modules
\begin{equation}\label{eq:int-fact}
  \mathop{\overrightarrow{\bigotimes}}\limits_{t\in\R} \mathcal{B}_{\mu(t)}^{\mathrm{win}}
  \xrightarrow{\;\sim\;}
  \mathcal{A}_Q^{+,\mathrm{twist}},
\end{equation}
where the tensor product is the filtered union over finite subsets of $\R$, ordered by
increasing $t$, with transition maps given by inserting units.
\end{theorem}

\begin{proof}
Projection to dimension zero splits every unit inclusion. In dimension $\mathbf{v} \neq \mathbf{0}$,
Proposition~\ref{prop:window-comp} and Lemma~\ref{lem:external-windows} (both the split
identification $\mathcal{B}_{\mu(t),\mathbf{v}_r}^{\mathrm{win}} \cong K_0(\mathcal{S}_{\mu(t),\mathbf{v}_r})$
and the external-window isomorphism~\eqref{eq:external-window-iso}) identify the source of
\eqref{eq:int-fact} with
\[
  \bigoplus_{\substack{t_1 < \dots < t_k,\; \mathbf{v}_r \neq \mathbf{0}\\ \mathbf{v}_1 + \dots + \mathbf{v}_k = \mathbf{v}}}
  K_0\bigl(\mathcal{S}_{\mu(t_\bullet),\mathbf{v}_\bullet}^{\mathrm{ext}}\bigr).
\]
Each summand maps via $K_0(H_{\mathbf{v}_\bullet}^{\mathcal{Y},\mathrm{int}})$.
Exhausting~\eqref{eq:cat-slope} by finite energy sublevels (Lemma~\ref{lem:finite-sublevel})
and commutation of $K_0$ with filtered unions identify this direct sum with
$K_T(\mathcal{Y}_{\mathbf{v}}^{\ov{Q}})$. In dimension zero the map is $\Id_{R(T)}$.
\end{proof}

\subsubsection{Comparison with shuffle slope factors}

For variables $z', z''$ of the subrepresentation and quotient, let $\star$ denote the sum over
vertexwise shuffles of $F(z') G(z'') \prod_{i,j,a,b} \zeta_{ij}(z'_{ia}/z''_{jb})$, with
shuffle kernel~\cite[(2.2)--(2.3)]{Neg23}
\begin{equation}\label{eq:shuffle-kernel}
  \zeta_{ij}(x)
  = \left(\frac{1 - x/q}{1 - x}\right)^{\delta_{ij}}
    \prod_{e:i\to j} (t_e^{-1} - x)
    \prod_{e:j\to i} \left(1 - \frac{t_e}{qx}\right).
\end{equation}

\begin{lemma}\label{lem:bicharacter}
For classes $a, b$ of dimensions $\mathbf{u}, \mathbf{v}$, the character
map~\eqref{eq:shuffle-char} satisfies
\begin{equation}\label{eq:bicharacter}
\begin{gathered}
  \iota_{\mathbf{u}+\mathbf{v}}(a *_{\mathrm{int}} b)
  = C(\mathbf{u},\mathbf{v})\bigl(\iota_{\mathbf{u}}(a) \star \iota_{\mathbf{v}}(b)\bigr),\\
  C(\mathbf{u},\mathbf{v})
  = q^{\mathbf{u}\cdot\mathbf{v}} \prod_{e:i\to j} t_e^{u_i v_j} q^{u_j v_i} \in R(T)^\times.
\end{gathered}
\end{equation}
\end{lemma}

\begin{proof}
On a two-step flag, the moment map of upper-triangular arrows has the two block moment maps on
its diagonal, while the remaining upper block takes values in $q^{-1}U$ of~\eqref{eq:twisted-det}.
Its derived Koszul complex contributes $\lambda_{-1}((q^{-1}U)^\vee)$ by the exterior-degree
filtration, and inclusion of the triangular arrow space contributes the conormal Euler factors
of the missing lower blocks. Parabolic induction sums over coordinate flags weighted by their
cotangent Euler denominators, as in~\cite[proof of Proposition~2.7]{Neg23-2}. At a fixed flag,
put $x = z'/z''$ for each indicated variable pair. Including the twisted determinant
in~\eqref{eq:twisted-det}, the three factor types are
\begin{align*}
  i = j\colon &\qquad \frac{(1 - q/x)(-x)}{1 - x} = q\,\frac{1 - x/q}{1 - x},\\
  e\colon i\to j,\; (i,j)\colon &\qquad 1 - t_e x = t_e(t_e^{-1} - x),\\
  e\colon i\to j,\; (j,i)\colon &\qquad (1 - qx/t_e)(-t_e/x) = q\left(1 - \frac{t_e}{qx}\right).
\end{align*}
A loop contributes both arrow factors. Multiplying over all pairs and summing over flags
yields~\eqref{eq:bicharacter}. The gauge-character localization used in the flag formula is
injective on the Laurent polynomial ring, and $C(\mathbf{u},\mathbf{v})$ is already a unit in
$R(T)$.
\end{proof}

Twisting by the bicharacter $C$ defines the associative multiplication
$F \star_C G = C(\mathbf{u},\mathbf{v})(F \star G)$. For a single arrow $e\colon i\to j$ with
$i \neq j$, the two orders give $C(e_i, e_j) = t_e$ and $C(e_j, e_i) = q$. Because rescaling
homogeneous pieces by a function of dimension alters a 2-cocycle only by a symmetric
coboundary, $C$ is nontrivial whenever $Q$ has a non-loop arrow, so $*_{\mathrm{int}}$ cannot
be identified with $\star$ by dimension-wise rescaling.

Set $\F = \Frac R(T)$, and let $\mathscr{S}_{\mathbf{v}}$ be the $\F$-vector space of symmetric
Laurent polynomials in $\F[z_{ia}^{\pm 1}]^{W_{\mathbf{v}}}$ satisfying, for every
$e\colon i \to j$, the wheel conditions~\cite[(2.15)]{Neg23-2}:
\[
  F\big|_{z_{ia} = q z_{jb}/t_e = q z_{ic}}
  = F\big|_{z_{ja} = t_e z_{ib} = q z_{jc}}
  = 0
  \qquad (a \neq c;\; a,b,c \text{ pairwise distinct if } i = j).
\]

\begin{corollary}\label{cor:shuffle-id}
For every $\mathbf{m} \in \R^I$ and $\mathbf{v} \in \N^I$, the character map identifies
\[
  \mathcal{B}_{\mathbf{m},\mathbf{v}}^{\mathrm{win}} \otimes_{R(T)} \F
  \xrightarrow{\;\sim\;}
  \mathscr{S}_{\mathbf{v}} \cap \bigl(\mathscr{P}_{\mathbf{m},\mathbf{v}} \otimes_{R(T)} \F\bigr).
\]
\end{corollary}

\begin{proof}
Truncation pushforward identifies coherent $K_0$ of the classical and derived moment fibres,
and the composite $t_0 \mathcal{Y}_{\mathbf{v}}^{\ov{Q}} \to \mathcal{Y}_{\mathbf{v}}^{\ov{Q}} \to \mathcal{X}_{\mathbf{v}}^{\ov{Q}}$
is the classical closed immersion. Hence~\eqref{eq:shuffle-char} agrees with
\cite[(2.9)]{Neg23-2}. For the full coefficient torus, $\iota_{\mathbf{v}} \otimes_{R(T)} \F$
is an isomorphism onto $\mathscr{S}_{\mathbf{v}}$ by~\cite[Corollary~2.16 and footnote~3]{Neg23-2}:
when $E \neq \varnothing$, setting $q = 1$ and $t_e = s^{-1}$ gives weights $1, -1$ on original
and reverse arrows as required in~\cite[(2.43), Lemma~2.4.1(d)]{VV22}, while for
$E = \varnothing$ the classical doubled space is a point and $\iota_{\mathbf{v}}$ is the
identity.

Assume first that $\mathbf{m} \in \Q^I$ and apply~\eqref{eq:int-fact} over $\F$ to
$\mu(t) = \mathbf{m} + t\mathbf{1}$. In positive dimension $\mathbf{w}$, a nonzero factor
requires $\mu(t)\cdot\mathbf{w} \in \Z$, hence $t \in \Q$. By Lemma~\ref{lem:char-in-P} and
\cite[Definitions~3.3 and~3.6]{Neg23}, $\iota_{\mathbf{w}}$ maps each window into the
corresponding positive shuffle slope factor. Compare the ordered multiplication isomorphism
\eqref{eq:int-fact} with the increasing-$t$ shuffle factorization of~\cite[Theorem~1.1]{Neg23}.
On each degree tuple $(\mathbf{v}_1,\dots,\mathbf{v}_k)$ summing to $\mathbf{v}$ at occupied
parameters $t_1 < \dots < t_k$, the induced comparison on tensor products is
\[
  \left(\prod_{r < s} C(\mathbf{v}_r, \mathbf{v}_s)\right)
  \bigotimes_{r=1}^k \iota_{\mathbf{v}_r}\big|_{\mathcal{B}_{\mu(t_r),\mathbf{v}_r}^{\mathrm{win}}}
  \qquad \text{after extension to } \F.
\]
By~\eqref{eq:bicharacter}, this block-diagonal map intertwines the two ordered multiplication
isomorphisms with the ambient character isomorphism $\iota_{\mathbf{v}} \otimes_{R(T)} \F$.
Every block is therefore an isomorphism. Taking the singleton block at $t = 0$ proves the claim
for rational $\mathbf{m}$.

For $\mathbf{v} \neq \mathbf{0}$ and arbitrary $\mathbf{m} \in \R^I$, both sides vanish if
$\mathbf{m}\cdot\mathbf{v} \notin \Z$. Otherwise, choose a rational point $\mathbf{m}'$ in the
same relatively open face of the locally finite arrangement $\mathbf{x}\cdot\mathbf{k} \in \Z$
($\mathbf{0} \neq \mathbf{k} \le \mathbf{v}$, $\mathbf{k} \in \N^I$). Such points are dense in
the rational affine subspace cut out by the active equalities, and only finitely many walls
meet a neighborhood of $\mathbf{m}$. Replacing $\mathbf{m}$ by $\mathbf{m}'$ preserves
$\mathbf{m}\cdot\mathbf{v}$ as well as all floors and ceilings in~\eqref{eq:slope-ineq}
and~\eqref{eq:shuffle-deg-bound}, so both spaces coincide with those at $\mathbf{m}'$.
Dimension zero gives $\F$.
\end{proof}


\begin{thebibliography}{BZNP17}

\bibitem[Bar15]{Bar15}
Clark Barwick,
\emph{On exact $\infty$-categories and the Theorem of the Heart},
Compositio Mathematica \textbf{151} (2015), 2160--2186.

\bibitem[BFK19]{BFK19}
Matthew Ballard, David Favero, and Ludmil Katzarkov,
\emph{Variation of geometric invariant theory quotients and derived categories},
Journal f\"ur die reine und angewandte Mathematik (Crelles Journal) \textbf{746} (2019), 235--303.

\bibitem[BZNP17]{BZNP17}
David Ben-Zvi, David Nadler, and Anatoly Preygel,
\emph{Integral transforms for coherent sheaves},
Journal of the European Mathematical Society \textbf{19}, no.~12 (2017), 3763--3812.

\bibitem[BGT13]{BGT13}
Andrew J. Blumberg, David Gepner, and Gon\c{c}alo Tabuada,
\emph{A universal characterization of higher algebraic $K$-theory},
Geometry \& Topology \textbf{17} (2013), 733--838.

\bibitem[BGT14]{BGT14}
Andrew J. Blumberg, David Gepner, and Gon\c{c}alo Tabuada,
\emph{Uniqueness of the multiplicative cyclotomic trace},
Advances in Mathematics \textbf{260} (2014), 191--232.

\bibitem[BP26]{BP26}
Chenjing Bu, Tudor P\u{a}durariu, and Yukinobu Toda,
\emph{Semiorthogonal decompositions for stacks},
arXiv:2605.25976 (2026).

\bibitem[CG97]{CG97}
Neil Chriss and Victor Ginzburg,
\emph{Representation Theory and Complex Geometry},
Birkh\"auser, Boston, 1997.

\bibitem[Dav17]{Dav17}
Ben Davison,
\emph{The critical CoHA of a quiver with potential},
Quarterly Journal of Mathematics \textbf{68}, no.~2 (2017), 635--703.

\bibitem[Dav23]{Dav23}
Ben Davison,
\emph{The integrality conjecture and the cohomology of preprojective stacks},
Journal f\"ur die reine und angewandte Mathematik (Crelles Journal) \textbf{804} (2023), 105--154.

\bibitem[HLS20]{HLS20}
Daniel Halpern-Leistner and Steven V. Sam,
\emph{Combinatorial constructions of derived equivalences},
Journal of the American Mathematical Society \textbf{33}, no.~3 (2020), 735--773.

\bibitem[Hir17]{Hir17}
Yuki Hirano,
\emph{Derived Kn\"orrer periodicity and Orlov's theorem for gauged Landau--Ginzburg models},
Compositio Mathematica \textbf{153}, no.~5 (2017), 973--1007.

\bibitem[Isik13]{Isik13}
Mehmet Umut Isik,
\emph{Equivalence of the derived category of a variety with a singularity category},
International Mathematics Research Notices \textbf{2013}, no.~12 (2013), 2787--2808.

\bibitem[KS11]{KS11}
Maxim Kontsevich and Yan Soibelman,
\emph{Cohomological Hall algebra, exponential Hodge structures and motivic Donaldson--Thomas invariants},
Communications in Number Theory and Physics \textbf{5}, no.~2 (2011), 231--352.

\bibitem[Liu25]{Liu25}
Henry Liu,
\emph{Multiplicative vertex algebras and quantum loop algebras},
Journal of the London Mathematical Society \textbf{112}, no.~2 (2025), e70270. arXiv:2210.04773v2.

\bibitem[Lur17]{Lur17}
Jacob Lurie,
\emph{Higher Algebra},
version of 18 September 2017, \url{https://www.math.ias.edu/~lurie/papers/HA.pdf}.

\bibitem[Nak01]{Nak01}
Hiraku Nakajima,
\emph{Quiver varieties and finite dimensional representations of quantum affine algebras},
Journal of the American Mathematical Society \textbf{14}, no.~1 (2001), 145--238.

\bibitem[Neg23]{Neg23}
Andrei Negu\c{t},
\emph{Shuffle algebras for quivers and $R$-matrices},
Journal of the Institute of Mathematics of Jussieu \textbf{22}, no.~6 (2023), 2583--2618.

\bibitem[Neg23-2]{Neg23-2}
Andrei Negu\c{t},
\emph{Shuffle algebras for quivers and wheel conditions},
Journal f\"ur die reine und angewandte Mathematik (Crelles Journal) \textbf{795} (2023), 139--182.

\bibitem[Neg26]{Neg26}
Andrei Negu\c{t},
\emph{A new new coproduct on quantum loop algebras},
arXiv:2602.01130v3 (2026).

\bibitem[Pad19]{Pad19}
Tudor P\u{a}durariu,
\emph{K-theoretic Hall algebras for quivers with potential},
arXiv:1911.05526 (2019).

\bibitem[Pad23]{Pad23}
Tudor P\u{a}durariu,
\emph{Categorical and K-theoretic Hall algebras for quivers with potential},
Journal of the Institute of Mathematics of Jussieu \textbf{22}, no.~6 (2023), 2717--2747.

\bibitem[Pad23-2]{Pad23-2}
Tudor P\u{a}durariu,
\emph{K-theoretic Hall algebras of quivers with potential as Hopf algebras},
International Mathematics Research Notices \textbf{2023}, no.~7 (2023), 5781--5815.

\bibitem[Pad24]{Pad24}
Tudor P\u{a}durariu,
\emph{Generators for K-theoretic Hall algebras of quivers with potential},
Selecta Mathematica \textbf{30}, no.~1 (2024), 4.

\bibitem[PT24]{PT24}
Tudor P\u{a}durariu and Yukinobu Toda,
\emph{Categorical and $K$-theoretic Donaldson--Thomas theory of $\mathbb{C}^3$ (part I)},
Duke Mathematical Journal \textbf{173}, no.~10 (2024), 1973--2038. arXiv:2207.01899.

\bibitem[PT25]{PT25}
Tudor P\u{a}durariu and Yukinobu Toda,
\emph{Quasi-BPS categories for symmetric quivers with potential},
Compositio Mathematica \textbf{161}, no.~8 (2025), 1799--1854.

\bibitem[PT26]{PT26}
Tudor P\u{a}durariu and Yukinobu Toda,
\emph{The categorical DT/PT correspondence and quasi-BPS categories for local surfaces},
Moduli \textbf{3} (2026), e1.

\bibitem[Pre11]{Pre11}
Anatoly Preygel,
\emph{Thom--Sebastiani \& Duality for Matrix Factorizations},
arXiv:1101.5834 (2011).

\bibitem[Qui73]{Qui73}
Daniel Quillen,
\emph{Higher algebraic $K$-theory: I},
in \emph{Algebraic $K$-theory, I: Higher $K$-theories}, Lecture Notes in Mathematics \textbf{341},
Springer, Berlin, 1973, 85--147.

\bibitem[SV20]{SV20}
Olivier Schiffmann and Eric Vasserot,
\emph{On cohomological Hall algebras of quivers: generators},
Journal f\"ur die reine und angewandte Mathematik (Crelles Journal) \textbf{760} (2020), 59--132.

\bibitem[SVdB17]{SVdB17}
\v{S}pela \v{S}penko and Michel Van den Bergh,
\emph{Non-commutative resolutions of quotient singularities for reductive groups},
Inventiones mathematicae \textbf{210}, no.~1 (2017), 3--67.

\bibitem[Tho87]{Tho87}
R.~W. Thomason,
\emph{Algebraic $K$-theory of group scheme actions},
in \emph{Algebraic Topology and Algebraic $K$-Theory}, edited by William Browder,
Annals of Mathematics Studies \textbf{113}, Princeton University Press, Princeton, NJ, 1987, 539--563.

\bibitem[VV22]{VV22}
Michela Varagnolo and Eric Vasserot,
\emph{K-theoretic Hall algebras, quantum groups and super quantum groups},
Selecta Mathematica \textbf{28}, no.~1 (2022), 7.

\bibitem[VV23]{VV23}
Michela Varagnolo and Eric Vasserot,
\emph{Quantum loop groups and critical convolution algebras},
arXiv:2302.01418 (2023).

\bibitem[YZ18]{YZ18}
Yaping Yang and Gufang Zhao,
\emph{The cohomological Hall algebra of a preprojective algebra},
Proceedings of the London Mathematical Society \textbf{116}, no.~5 (2018), 1029--1074.

\bibitem[Zhu25]{Zhu25}
Tianqing Zhu,
\emph{Maulik-Okounkov quantum loop groups and Drinfeld double of preprojective $K$-theoretic Hall algebras},
arXiv:2511.02161v3 (2025, revised 2026).

\end{thebibliography}
\end{document}